\documentclass{elsarticle}
\usepackage[colorlinks=true]{hyperref}
\usepackage{graphicx} 
\usepackage{amsmath, amssymb, amsfonts, amstext, amsthm, textcomp, comment,bbm, mathtools}
\usepackage{comment}
\usepackage{nccmath,enumitem, bbm, comment, lineno, braket}
\newtheorem{conj}{Conjecture}
\usepackage[left=3.5cm, right=3.5cm, top=4cm, bottom=4cm]{geometry}

\newtheorem{theorem}{Theorem}[section]
\newtheorem{lemma}[theorem]{Lemma}
\newtheorem{corollary}[theorem]{Corollary}
\newtheorem{proposition}[theorem]{Proposition}

\newcommand{\R}{\mathbb{R}}
\theoremstyle{definition}
\newtheorem{prob}[theorem]{Problem}
\newtheorem{definition}[theorem]{Definition}
\newtheorem{example}[theorem]{Example}
\newtheorem{claim}{Claim}

\theoremstyle{remark}
\newtheorem{remark}[theorem]{Remark}

\usepackage{float}
\usepackage{tikz, pgfplots}

\DeclareMathOperator{\N}{\mathbb{N}}
\usepackage{lineno}

\begin{document}

\title{Graph operations preserving property (P)}
\author{Pavankumar Raickwade}
\ead{prraickwade@gmail.com}
\date{}
\address{Department of Industrial Engineering and Operations Research, Indian Institute of Technology Bombay, India}

\begin{abstract}
     Let $G$ be a simple and undirected graph on $n$ vertices. For a real symmetric matrix $A$, we use $A(i)$ to denote the principal submatrix of $A$ obtained by deleting $i^\text{th}$ row and column. We say that $G$ has property (P) if there exists a real symmetric nonsingular matrix $A$ whose underlying graph is $G$ and whose principal submatrices $A(i)$ has nullity one, for every $i$. 
     The study of graphs having property (P) has received considerable attention over the past decade, with particular emphasis on their structural characterization and the preservation of property (P) under graph operations. 
     In this article, we introduce two new graph operations, namely edge-expansion and edge-one perturbation. We first establish that edge-expansion preserves property (P) for arbitrary graphs. As applications, we investigate several families of bicyclic graphs, including $\theta(p,q,r), \infty(p,q,r)$ and $\infty(p,q)$, and obtain sufficient conditions on their parameters that ensures property (P). 
     We further prove that every bicyclic graph admitting a perfect matching has property (P). 
     We then study edge-one perturbations, which add an edge to existing graphs without changing the vertex size. In particular, edge-one perturbations of trees are unicyclic graphs and those of unicyclic graphs are bicyclic graphs. 
     We show that edge-one perturbations of trees and unicyclic graphs preserve property (P), thereby providing a systematic approach to constructing unicyclic and bicyclic graphs with property (P). We formulate two open conjectures concerning preservation of property (P) under edge-one perturbations and provide evidence supporting those conjectures. Our results also yield relatively elementary proofs of several recent results on property (P).\\

     
\end{abstract}

\maketitle

\section{Introduction}
Throughout this article, we consider simple, connected (unless mentioned otherwise) and undirected graphs. Let $S_n$ denote the set of all $n\times n$ real symmetric matrices. For $A=[a_{ij}]\in S_n$, we define the {\it underlying graph of $A$} as the graph $G(A)=(V(A), E(A))$, where
\[
    V(A):=\{v_1, \ldots, v_n\},\quad \text{and}\quad E(A):=\{(v_i,v_j)\mid i\neq j, ~ a_{ij}\neq 0\}.
\]
The notion of a P-vertex was introduced and investigated in \cite{Jhon,Kim0}. For $A\in S_n$, a vertex $v_i\in V(A)$ is called a {\it P-vertex} of $A$ if $\text{nullity}(A(i))=\text{nullity}(A)+1$,  where $A(i)$ denotes the principal submatrix of $A$ obtained by deleting the $i^{\text{th}}$ row and column. 
By Cauchy-interlacing theorem, we know that  $|\text{nullity}(A(i)) - \text{nullity} (A)|\leq 1.$ 
Consequently, if $A$ is invertible and $\det A(i)=0$, then vertex $v_i$ is a P-vertex of $A$. 

The notion of full P-vertices is relevant in both matrix theory and spectral graph theory. We illustrate this through a connection with the extremal structure of cones of $k$-positive semidefinite matrices.
Let $S^{n,k}_+$ denote the set of all $n\times n$ real symmetric matrices whose every $k\times k$ principal submatrix is a positive semidefinite matrix. 

\begin{theorem}[{\cite[Theorem 4.4]{GOUVEIA2022106820}}]\label{thm:abhishek}
    Let $A\in S^{n,n-1}_+$ be nonsingular and not positive semidefinite. Then $A$ spans an extreme ray of $S^{n,n-1}_+$ if and only if $\text{nullity}(A(i))=1$ for every $i\in \{1,\ldots, n\}$, i.e., every vertex of $G(A)$ is a P-vertex of $A$.
\end{theorem}
Theorem~\ref{thm:abhishek} reveals an interesting connection between full P-vertices and the extremal structure of $S^{n,k}_+$. We mention this connection\footnote{The remarkable connection of P-vertices in the study of $S^{n,n-1}_+$ was pointed out to me by Dr. Abhishek Pathapati, Department of IEOR, IIT Bombay, during a discussion on this topic.} to illustrate the broader relevance of P-vertices, although a further investigation of this connection is beyond the scope of the present paper.

For a graph $G$ with vertices $\{v_1, \ldots, v_n\}$ and edge set $E(G)$, define 
\[
    S(G):=\Set{A=[a_{ij}]\in S_n \ |\  i\neq j,~ a_{ij}\neq 0 ~\Longleftrightarrow~ (v_i,v_j)\in E(G)}.
\]
Hence, $S(G)=\{A\in S_n\mid G(A)=G\}$. The {\it full P-vertex problem} is to identify graphs $G$ for which there exists a nonsingular $A\in S(G)$ such that every vertex $v_i\in V(G)$ is a P-vertex of $A$, i.e., $\det A(i)=0$ for every $1\leq i\leq n$. In \cite{HOWLADER202574}, the following useful framework was proposed to facilitate the investigation of graphs that admit an affirmative answer to the full P-vertex problem, and since then it has been used extensively, see, for example, \cite{ arunkumar2026pvertexproblemgraphsperfect,  arunkumar2026zerosuminverserealizationpropertyp,SHARMA2025}. 
\begin{definition}
    A graph $G$ on $n$ vertices is said to have {\it property (P)} if there exists $A\in S(G)$ such that $\det A\neq 0$ and $\det (A(i))=0$ for every $i\in \{1,\ldots, n\}$. Equivalently, $G$ has property (P) if there exists an invertible $A\in S(G)$ such that all the diagonal entries of $A^{-1}$ are zero. In such case, we say that $A$ yields property (P) for $G$.
\end{definition}

The full P-vertex problem was initially studied for paths and stars in \cite{Kim}, where the authors conjectured several open problems involving the extremal cardinality of P-vertices of some selected graphs, and subsequently almost all of them were resolved  \cite{And,And1,Du1,Eri}. In particular, \cite{And1} characterizes trees having property (P), while \cite{And} establishes that every cycle possess property (P). A full characterization of unicyclic graphs having property (P) was later obtained in \cite{HOWLADER202574}.

In \cite{SHARMA2025}, authors study graph operations that preserve property (P), and provide several insightful connections of property (P) with perfect matchings. We recall below some of the main results of \cite{SHARMA2025} that are relevant to the present work.
\begin{theorem}\label{prop:useful}
    The following statements are true.
    \begin{enumerate}[label=\upshape(\roman*)]
        \item \emph{(\cite[Theorem~3.3]{SHARMA2025})} \label{tree-iff-sharma}
            A tree has property (P) if and only if it has a perfect matching.
        \item \emph{(\cite[Theorem~3.8]{SHARMA2025})}\label{unicyclic-iff-sharma}
            A bipartite unicyclic graph has property (P) if and only if it has a perfect matching.        
        \item \emph{(\cite[Theorem 3.1]{SHARMA2025})}\label{bipartite-matching-sharma}
            If a bipartite graph has a perfect matching, then it has property (P).
        \item 
            \emph{(\cite[Theorem 5.3]{SHARMA2025})} \label{cdot-sharma} 
            If graphs $G$ and $H$ have property (P), then the graph obtained by joining $G$ and $H$ by means of an edge, denoted by $G\cdot H$, also has property (P).
    \end{enumerate}
\end{theorem}

Theorem~\ref{prop:useful}\ref{cdot-sharma} motivates the investigation of other graph operations that preserve property (P). In this context, we define the following graph operations.

\begin{definition}[Edge-expansion]\label{def:expa}
    For a graph $G$ and $(u,v)\in E(G)$, let  $expa(G, (u,v))$ be the graph obtained by adding two new vertices $x, y$ and replacing the edge $(u,v)$ by a path $u-x-y-v$ in $G$. That is, $ V(expa(G,(u,v))):=V(G)\cup \{x,y\}$ and 
    \[
        E(expa(G,(u,v))):= (E(G)\setminus\{(u,v)\})\cup \{(u,x), (x,y), (y,v)\}.
    \]
    \begin{figure}[H]
        \centering
        \begin{tikzpicture}[scale=0.6]
                \filldraw (0,0) circle (3pt) node [anchor=east] {$u$};
                \filldraw (5,0) circle (3pt) node [anchor=west] {$v$};
                \filldraw (1,1) circle (3pt);
                \filldraw (2,1) circle (3pt);
                \filldraw (3,1) circle (3pt);
                \filldraw (4,1) circle (3pt);
                \filldraw (1,-1) circle (3pt);
                \filldraw (2,-1) circle (3pt);
                \filldraw (3,-1) circle (3pt);
                \filldraw (4,-1) circle (3pt);
                
                \draw (0,0) -- (5,0);
                \draw (0,0) -- (1,1) -- (2,1);
                \draw (2,1) -- (3,1);
                \draw (3,1) -- (4,1) -- (5,0);
                \draw (0,0) -- (1,-1) -- (2,-1);
                \draw (2,-1) -- (3,-1);
                \draw (3,-1) -- (4,-1) -- (5,0);
                
                \begin{scope}[xshift=8cm]
                \filldraw (0,0) circle (3pt) node [anchor=east] {$u$};
                \filldraw (2,0) circle (3pt) node [anchor=north] {$x$};
                 \filldraw (3,0) circle (3pt) node [anchor=north] {$y$};
                \filldraw (5,0) circle (3pt) node [anchor=west] {$v$};
                \filldraw (1,1) circle (3pt);
                \filldraw (2,1) circle (3pt);
                \filldraw (3,1) circle (3pt);
                \filldraw (4,1) circle (3pt);
                \filldraw (1,-1) circle (3pt);
                \filldraw (2,-1) circle (3pt);
                \filldraw (3,-1) circle (3pt);
                \filldraw (4,-1) circle (3pt);
                
                \draw[red] (0,0) -- (2,0)--(3,0)--(5,0);
                \draw (0,0) -- (1,1) -- (2,1);
                \draw (2,1) -- (3,1);
                \draw (3,1) -- (4,1) -- (5,0);
                \draw (0,0) -- (1,-1) -- (2,-1);
                \draw (2,-1) -- (3,-1);
                \draw (3,-1) -- (4,-1) -- (5,0);
                    
                \end{scope}
        \end{tikzpicture}
        \caption{Example of edge-expansion}
        \label{fig:placeholder}
    \end{figure}
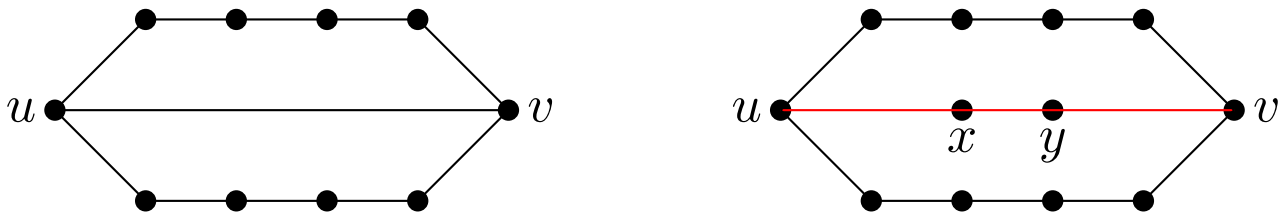
\end{definition}

\begin{definition}[Edge-one perturbation]
    Let $G$ be a graph with $V(G)=\{v_1,\ldots, v_n\}$.
    \begin{enumerate}[label=\upshape(\roman*)]
        \item 
            If $(v_i,v_j)\notin E(G)$, then $(v_i,v_j)$ is called a {\it perturbation edge}.
        \item 
            An {\it edge-one perturbation} of $G$ is a graph obtained by adding a perturbation edge (if exists) to $G$, and is denoted by $G_+$. That is, for a perturbation edge $(v_i,v_j)$, 
            \[
            G_+=\left(V(G), E(G)\cup \{(v_i,v_j)\}\right).
            \] 
            If required, we use the notation $G_+:=G + (v_i,v_j)$ to indicate the perturbation edge.
    \end{enumerate}
\end{definition}
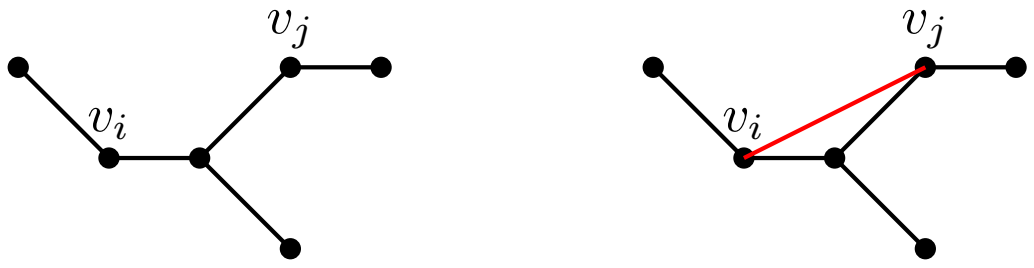
\begin{figure}[H]
    \centering
    \begin{tikzpicture}[scale=0.6]
    \filldraw (0,0) circle (3pt) node [anchor=south] {$v_i$};
    \filldraw (1,0) circle (3pt);
    \filldraw (2,1) circle (3pt) node [anchor=south] {$v_j$};
    \filldraw (3,1) circle (3pt);
    \filldraw (-1,1) circle (3pt);
    \filldraw (2,-1) circle (3pt);
        \draw [thick] (0,0)--(1,0)--(2,1)--(3,1);
        \draw [thick] (0,0)--(-1,1);
        \draw [thick] (1,0)--(2,-1);
    \begin{scope}[xshift=7cm]
        \filldraw (0,0) circle (3pt) node [anchor=south] {$v_i$};
    \filldraw (1,0) circle (3pt);
    \filldraw (2,1) circle (3pt) node [anchor=south] {$v_j$};
    \filldraw (3,1) circle (3pt);
    \filldraw (-1,1) circle (3pt);
    \filldraw (2,-1) circle (3pt);
        \draw [thick] (0,0)--(1,0)--(2,1)--(3,1);
        \draw [thick] (0,0)--(-1,1);
        \draw [thick] (1,0)--(2,-1);
    \draw [thick, color=red] (0,0)--(2,1);
    \end{scope}
    \end{tikzpicture}
    \caption{Example of an edge-one perturbation of a graph}
    \label{fig:tree-edge}
\end{figure}
The present note serves the following purposes.
\begin{enumerate}
    \item 
        We investigate whether the two graph operations defined above, namely, edge-expansion and edge-one perturbation, preserve property (P). 
    \item 
        We prove that edge-expansion preserves property (P). As consequences, we obtain condition on the parameters of bicyclic graphs  $\theta(p,q,r)$, $\infty(p,q,r)$ and $\infty(p,q)$ that ensures property (P).  We also prove that a bicyclic graph admitting a perfect matching has property (P), thereby extending one direction of Theorem~\ref{prop:useful}\ref{unicyclic-iff-sharma} to arbitrary bicyclic graphs.
    \item 
        We propose the following conjecture regarding the edge-one perturbation operation, and establish its validity for trees and unicyclic graphs.
        \begin{conj}\label{conj-1}
             Let $G$ be a non-complete graph. If $G$ has property (P), then so does $G_+$.
        \end{conj}
        Notice that, for a unicyclic graph $G$, $G_+$ is a bicyclic graph. Hence, we first study bicyclic graphs having property (P) using the edge-expansion result, and then employ this theory to establish the validity of Conjecture~\ref{conj-1} for unicyclic graphs.
    \item 
        We also consider the following weaker version of Conjecture~\ref{conj-1} and obtain a sufficient matrix theoretic condition that ensures its validity.
        \begin{conj}\label{conj-weak}
            Let $G$ be a non-complete graph having property (P). Then there exists a perturbation edge $(v_i,v_j)$ such that $G_+:= G + (v_i,v_j)$ has property (P).
        \end{conj}
    \item 
         As applications of our results, we recover one of the main results of \cite{And}, which states that every cycle has property (P), through a considerably shorter proof. We also provide alternative and more elementary proofs of the main results of \cite{SHARMA2025}, namely, Theorem~\ref{prop:useful}\ref{bipartite-matching-sharma} and Theorem~\ref{prop:useful}\ref{cdot-sharma}.
\end{enumerate}

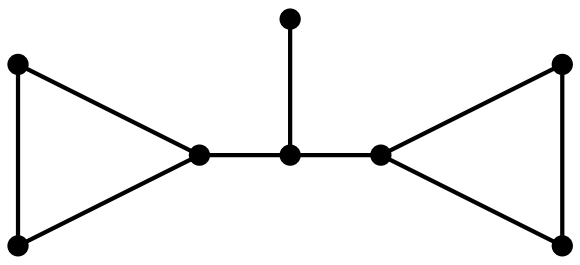
\begin{figure}[H]
    \centering
    \begin{tikzpicture}[scale=0.6]
        \filldraw (0,0) circle (3pt);
        \filldraw (1,0) circle (3pt);
        \filldraw (-2,1) circle (3pt);
        \filldraw (-2,-1) circle (3pt);
        \filldraw (4,1) circle (3pt);
        \filldraw (4,-1) circle (3pt);
        \filldraw (1,1.5) circle (3pt);
        \filldraw (2,0) circle (3pt);
        \draw[thick] (0,0)--(-2,1)--(-2,-1)--(0,0)--(1,0);
        \draw[thick] (1,0)--(2,0)--(4,1)--(4,-1)--(2,0);
        \draw[thick] (1,0)--(1,1.5);
    \end{tikzpicture}
    \caption{Example of a graph having property (P) but not a perfect matching}
    \label{conj-2-counter}
\end{figure}

Theorems~\ref{prop:useful}\ref{tree-iff-sharma} and \ref{unicyclic-iff-sharma} motivate the following claim. 
\begin{claim}\label{conj-2}
    A graph $G$ on even number of vertices has property (P) if and only if it admits a perfect matching.
\end{claim}
However, the graph in Figure~\ref{conj-2-counter} serves as a counterexample for the `only if' part of Claim~\ref{conj-2}, i.e., it has property (P) but does not admit a perfect matching (cf. Example~\ref{ex:conj-2} below).

Nevertheless, `if' part of the Claim~\ref{conj-2} still remains open, and thus, inspired by Theorem~\ref{prop:useful}~\ref{bipartite-matching-sharma}, we update the Claim~\ref{conj-2} as follows.
\begin{conj}\label{conj-3}
    Let $G$ be a graph. If $G$ admits a perfect matching, then $G$ has property (P).
\end{conj} 
We remark that Conjecture~\ref{conj-3} has recently been resolved affirmatively in the preprint \cite{arunkumar2026pvertexproblemgraphsperfect}. 
For the sake of convenience, we refer to Conjecture~\ref{conj-1} as {\it EP-conjecture}\footnote{Short for edge-perturbation conjecture. This terminology is suggested by Prof. K. C. Sivakumar, Department of Mathematics, IIT Madras.}, and Conjecture~\ref{conj-weak} as {\it weak EP-conjecture}. We regard the EP-conjecture as a more intuitive formulation than Conjecture~\ref{conj-3}. We also demonstrate that the validity of EP-conjecture implies that of Conjecture~\ref{conj-3}. Hence, investigating graph operations that preserve property (P) appears to be a natural approach in understanding property (P). 

This article is organized as follows. In Section~\ref{prelim}, we provide all the necessary preliminaries. In Section~\ref{sec:expa}, we consider edge-expansion operation and show that it preserves property (P)  (Theorem~\ref{expansion}). We also investigate property (P) for bicyclic graphs with perfect matching (Theorem~\ref{perf-mat-bicyc}). 
In Section~\ref{sec:weak-PR}, we investigate weak EP-conjecture, obtain sufficient conditions for its validity (Theorem~\ref{thm::general}) and pose an open problem (Problem~\ref{prob}).  In Section~\ref{application}, we show that the weak EP-conjecture is valid for paths, unicyclic graphs and bipartite graphs with perfect matching. As consequences we show that every cycle has property (P), recovering \cite[Theorem 4.2]{And}, and obtain alternative proofs of Theorems~\ref{prop:useful}\ref{bipartite-matching-sharma} and \ref{prop:useful}\ref{cdot-sharma}. In Section~\ref{evidence}, we investigate EP-conjecture for trees (Theorem~\ref{thm:tree}) and unicyclic graphs (Theorem~\ref{thm:unicyclic_+}). In Section~\ref{sec:discussion}, we show that the validity of EP-conjecture implies that of Conjecture~\ref{conj-3}.

\section{Preliminaries}\label{prelim}
First, we define some basic graph operations and collect preliminary results that we will use throughout this article. For more detailed exposition on the results represented here, refer \cite{HOWLADER202574}.  For $n\in \N$, let $P_n$ and $C_n$ denote the path and cycle on $n$ vertices, respectively.  By {\it order} of a path, we mean the number of vertices in that path, and by {\it length} of a path, we mean the number of edges.

\begin{definition}[Operation of attaching $P_n$]
    For a graph $G$ and $n\in \N$, let $G\centerdot P_n$ denote the graph obtained by attaching the path $P_n$ to a given vertex of $G$ by means of an edge.
\end{definition}

    \begin{figure}[H]
    \centering
    \begin{tikzpicture}[scale=0.8]
        \filldraw (0,0) circle (3pt);
        \filldraw (1,0) circle (3pt);
        \filldraw (1,1) circle (3pt);
        \filldraw (0,1) circle (3pt);
        \filldraw (1.8,1.8) circle (3pt);
        \draw[thick] (0,0)--(1,0)--(1,1)--(0,1)--(0,0);
        \draw[thick, red] (1,1)--(1.8,1.8);
        \node at (0.5,-0.5) {$C_4\centerdot P_1$};
        \begin{scope}[xshift=5cm]
        \filldraw (0,0) circle (3pt);
        \filldraw (0,1) circle (3pt);
        \filldraw (0.5,0.5) circle (3pt);
        \filldraw (1.5,0.5) circle (3pt);
        \filldraw (2.5,0.5) circle (3pt);
        \draw[thick] (0,0)--(0,1)--(0.5,0.5)--(0,0);
        \draw[thick, red] (0.5,0.5)--(1.5,0.5);
        \draw[thick] (1.5,0.5)--(2.5,0.5);
        \node at (1, -0.5) {$C_3\centerdot P_2$};
        \end{scope}
    \end{tikzpicture}
    \caption{Example for operation of attaching $P_n$ }
\end{figure}
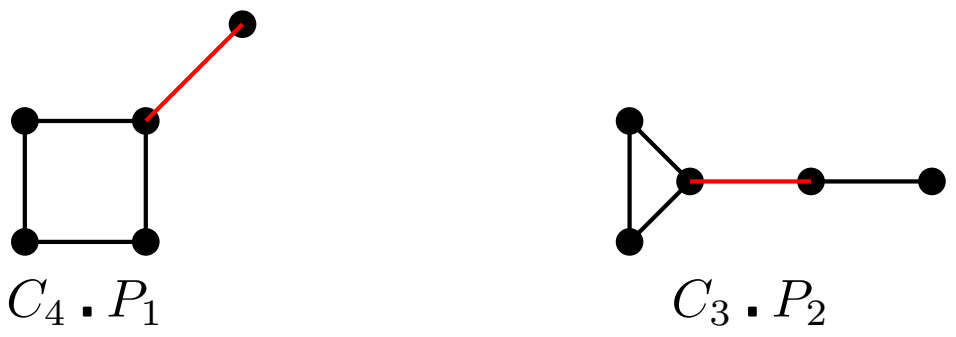

In \cite{HOWLADER202574}, the following characterization for $G\centerdot P_n$ to have property (P) is obtained. 

\begin{theorem}\label{theorem:path-attachement}
    Let $G$ be a graph. Then the following results hold.
    \begin{enumerate}[label=\upshape(\roman*)]
        \item \label{path-attachement:item(i)} \emph{(\cite[Theorem 2.3]{HOWLADER202574})} $G\centerdot P_1$ has property (P) if and only if $G\setminus \{v\}$ has property (P), where $v\in V(G)$ is the host vertex in $G$ for the pendant $P_1$ and $G\setminus \{v\}$ denote the graph obtained by deleting the vertex $v$ from $G$ (and all the edges that are incident on $v$).
        \item \label{path-attachement:item(ii)}\emph{(\cite[Corollary 3.5]{HOWLADER202574})}
            For even $n\in \N$, $G\centerdot P_n$ has property (P) if and only if $G$ has.
    \end{enumerate}
\end{theorem}

\begin{definition}
    Let $G$ be a graph.
    \begin{enumerate}[label=\upshape(\roman*)]
        \item 
            Let $G\odot_m P_1$ denote the graph obtained by attaching $m$ copies of $P_1$ to $m$ distinct vertices of $G$.
        \item 
            By $\mathcal{R}_G$, we denote the graph obtained by deleting all the pendant vertices along with their respective neighbours from $G$. If $G$ does not have any pendant vertex, then $\mathcal{R}_G:=G$.
    \end{enumerate}
\end{definition}
           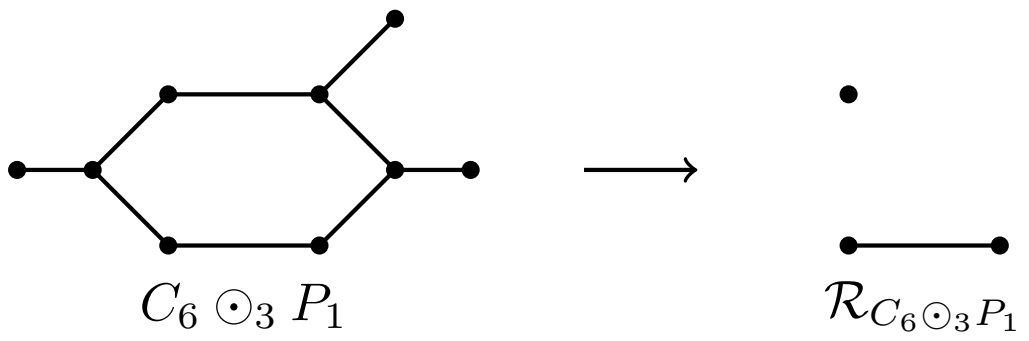
\begin{figure}[H]
                \centering
               \begin{tikzpicture}[scale=0.5]
                    \filldraw (0,0) circle (3pt);
                    \filldraw (2,0) circle (3pt);
                    \filldraw (3,1) circle (3pt);
                    \filldraw (2,2) circle (3pt);
                    \filldraw (0,2) circle (3pt);
                    \filldraw (-1,1) circle (3pt);
                    \filldraw (-2,1) circle (3pt);
                    \filldraw (3,3) circle (3pt);
                    \filldraw (4,1) circle (3pt);
                    \node at (1,-0.8) {$C_6\odot_3 P_1$};
                    \draw[thick] (0,0)--(2,0)--(3,1)--(2,2)--(0,2);
                    \draw[thick] (0,2)--(-1,1);
                    \draw[thick] (-1,1)--(0,0);
                    \draw[thick] (2,2)--(3,3);
                    \draw[thick] (3,1)--(4,1);
                    \draw[thick] (-1,1)--(-2,1);
                    \draw[thick, ->] (5.5,1)--(7,1);
                     \begin{scope}[xshift=9cm]
                     \filldraw (0,2) circle (3pt);
                     \filldraw (0,0) circle (3pt);
                     \filldraw (2,0) circle (3pt);
                     \draw[thick] (0,0)--(2,0);
                     \node at (1,-0.8) {$\mathcal{R}_{C_6\odot_3 P_1}$};
                     \end{scope}
                \end{tikzpicture}
                \caption{Example of $G\odot_m P_1$ and $\mathcal{R}_G$}
                \label{C63P1}
        \end{figure}
The next result follows immediately from Theorem~\ref{theorem:path-attachement}\ref{path-attachement:item(i)}.
\begin{proposition}\label{prop:path-attachement}
    A graph $G$ has property (P) if and only if $\mathcal{R}_G$ has property (P).
\end{proposition}

\begin{definition}[Antenna graph]
    A graph $G$ is called an {\it antenna graph} if it has more than one pendant vertices attached to a single vertex.
\end{definition}

\begin{figure}[H]
    \centering
    \begin{tikzpicture}[scale=0.7]
        \filldraw (0,0) circle (3pt);
        \filldraw (0,1) circle (3pt);
        \filldraw (0.5,0.5) circle (3pt);
        \filldraw (2,1) circle (3pt);
        \filldraw (2,0) circle (3pt);
        \filldraw (1.5,0.5) circle (3pt);
        \draw[thick] (0,0)--(0,1)--(0.5,0.5)--(0,0);
        \draw[thick] (0.5, 0.5)--(1.5,0.5)--(2,1);
        \draw[thick] (1.5, 0.5)--(2,0);
    \end{tikzpicture}
    \caption{Example of an antenna graph}
    \label{fig:placeholder}
\end{figure}
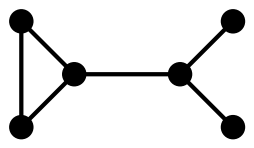

\begin{theorem}[{\cite[Theorem 4.3]{HOWLADER202574}}]\label{antenna-no}
    Antenna graph does not have property (P).
\end{theorem}

\begin{definition}[Pendant-paths deletion]\label{ghat}
    We use $\widehat{G}$ to denote the graph obtained by successively deleting pendant-paths\footnote{We say that a graph $G$ has a pendant-path $P_n$ if $G=H\centerdot P_n$ for some graph $H$. } of even order from $G$, until there are none.
\end{definition}

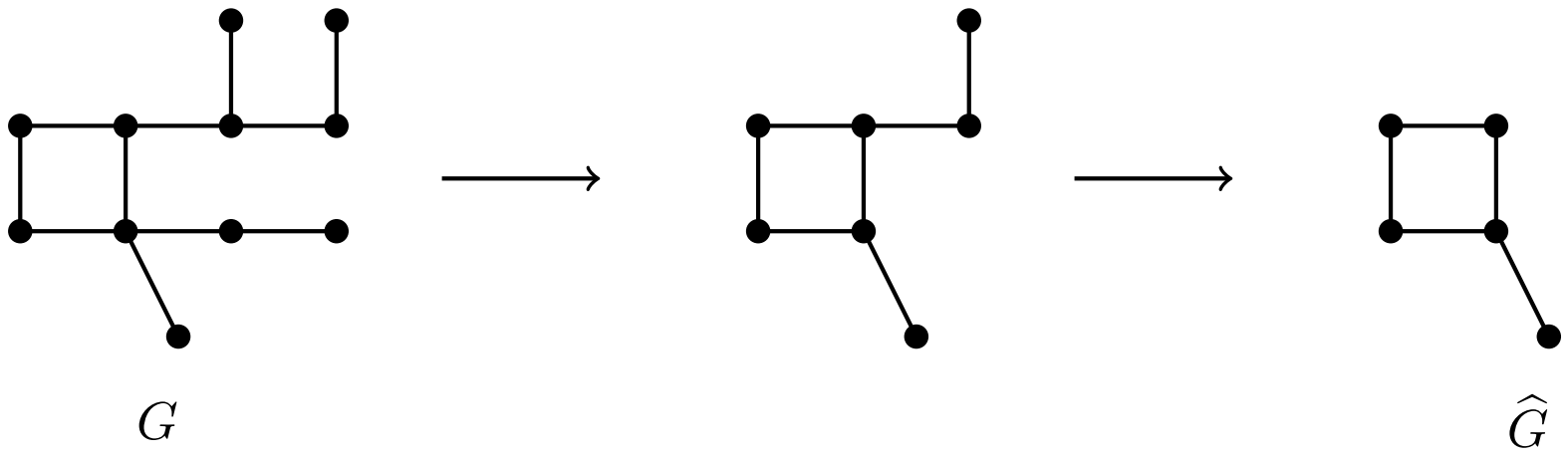
\begin{figure}[H]
    \centering
    \begin{tikzpicture}[scale=0.7]
        \filldraw (0,0) circle (3pt);
        \filldraw (1,0) circle (3pt);
        \filldraw (1,1) circle (3pt);
        \filldraw (0,1) circle (3pt);
        \filldraw (2,0) circle (3pt);
        \filldraw (1.5,-1) circle (3pt);
        \filldraw (2,1) circle (3pt);
        \filldraw (2,2) circle (3pt);
        \filldraw (3,1) circle (3pt);
        \filldraw (3,2) circle (3pt);
        \filldraw (3,0) circle (3pt);
        \draw[thick] (0,0)--(1,0)--(1,1)--(0,1)--(0,0);
        \draw[thick] (1,0)--(2,0)--(3,0);
        \draw[thick] (1,1)--(2,1)--(3,1)--(3,2);
        \draw[thick] (1,0)--(1.5,-1);
        \draw[thick] (2,1)--(2,2);
        \draw[thick, ->] (4, 0.5)--(5.5, 0.5);
        \node at (1.3,-1.8) {$G$};
        \begin{scope}[xshift=7cm]
            \filldraw (0,0) circle (3pt);
        \filldraw (1,0) circle (3pt);
        \filldraw (1,1) circle (3pt);
        \filldraw (0,1) circle (3pt);
        \filldraw (1.5,-1) circle (3pt);
        \filldraw (2,1) circle (3pt);
        \filldraw (2,2) circle (3pt);
        \draw[thick] (0,0)--(1,0)--(1,1)--(0,1)--(0,0);
        \draw[thick] (1,1)--(2,1);
        \draw[thick] (1,0)--(1.5,-1);
        \draw[thick] (2,1)--(2,2);
        \draw[thick, ->] (3, 0.5)--(4.5, 0.5);
        \begin{scope}[xshift=6cm]
            \filldraw (0,0) circle (3pt);
        \filldraw (1,0) circle (3pt);
        \filldraw (1,1) circle (3pt);
        \filldraw (0,1) circle (3pt);
        \filldraw (1.5,-1) circle (3pt);
        \draw[thick] (0,0)--(1,0)--(1,1)--(0,1)--(0,0);
        \draw[thick] (1,0)--(1.5,-1);
        \node at (1.3,-1.8) {$\widehat{G}$};
        \end{scope}
        \end{scope}
    \end{tikzpicture}
    \caption{Example for pendant-path deletion process}
    \label{fig:placeholder}
\end{figure}

By successively applying Theorem~\ref{theorem:path-attachement}\ref{path-attachement:item(ii)}, we get the following result.

\begin{proposition}[{\cite[Corollary 5.2]{HOWLADER202574}}]\label{prop:T-iff-T-hat}
   A graph $G$ has property (P) if and only if $\widehat{G}$ has property~(P).
\end{proposition}
We also make use of the following propositions.
\begin{proposition}[{\cite[Lemma 2.1]{HOWLADER202574}}]\label{connected_comp_P}
    Let $G$ be a graph whose components are given by $G_1,\ldots G_m$. Then, $G$ has property (P) if and only if each $G_i$ has property (P).
\end{proposition}

\begin{proposition}\label{prop:pv}
The following statements hold.
\begin{enumerate}[label=\upshape(\roman*)]
    \item \emph{({\cite[Theorem 4]{Kim}})}
        \label{pvpath}
    For $n\in \N$, a path $P_n$ has property (P) if and only if $n$ is even.
    \item \emph{(\cite[Theorem 4.2]{And})} \label{pvcycle}
        Every cycle has property (P).
\end{enumerate}
 
\end{proposition}

The following well known formulas will be useful in the squeal.

\begin{lemma}[Schur Complement formula]\label{schur-complement}
    For a block square matrix $M=\begin{bmatrix}
        A & B\\
        C & D
    \end{bmatrix}$ with $D$ being invertible, define \[M/D:=A-BD^{-1}C.\]

    Then the following holds.
    \begin{enumerate}[label=\upshape(\roman*)]
        \item 
            $\det M = \det D \det (M/D).$
        \item 
            If $M/D$ is invertible, then
            \[
                M^{-1}=\begin{bmatrix}
                    (M/D)^{-1} & -(M/D)^{-1}BD^{-1}\\
                    -D^{-1}C(M/D)^{-1} & D^{-1} + D^{-1}C (M/D)^{-1}BD^{-1}
                \end{bmatrix}.
            \]
    \end{enumerate}
    
\end{lemma}
\begin{lemma}[Sherman-Morrison-Woodbury formula]\label{Matrix-determinant-lemma}
    For a nonsingular matrix $A\in M_n$ and $U,V\in \R^{n\times m}$, one has 
    \begin{enumerate}[label=\upshape(\roman*)]
        \item 
            $\det (A + UV^\top) = \det A \det (I_m + V^\top A^{-1}U),$
        \item 
            If $\det (A + UV^\top)\neq 0$, then
        \[
            (A + UV^\top)^{-1} = A^{-1} - A^{-1} U (I_m + V^\top A^{-1}U)^{-1}V^\top A^{-1}.
        \]
    \end{enumerate}
\end{lemma}

We adopt the following notation throughout the paper. Let $G$ be a graph.
\begin{enumerate}
    \item 
        Vertex set and edge set of $G$ is denoted by $V(G)$ and $E(G)$, respectively.
    \item 
        If $G$ has $n$ vertices, then, unless otherwise mentioned, they are labelled as $\{v_1,\ldots, v_n\}$.
    \item 
        By $G\setminus S$ and $G\setminus \{(u,v)\},$ we denote the graphs obtained from $G$ by deleting the vertices $S\subseteq V(G)$ and the edge $(u,v)\in E(G)$, respectively. 
    \item 
        For $n\in \N$, we define $N_n:=\{1, \ldots n\}\subseteq \N$ and $\N_{\geq n}:=\{i\in \N\mid i\geq n\}$.
    \item 
        For $n\in \N$ and $i\in \N_n$, $e_i\in \R^n$ denotes the standard unit vector with one at $i^\text{th}$ position and zero everywhere else.

\end{enumerate}

\section{Edge expansion of a graph}\label{sec:expa}
We begin by considering edge-expansion operation, as defined in Definition~\ref{def:expa}.
\begin{theorem}\label{expansion}
    If $G$ has property (P), then so does $expa(G, e)$ for every $e\in E(G)$.
\end{theorem}
\begin{proof}
    Suppose $G$ has property (P) and $A=[a_{ij}]\in S(G)$ yields property (P) for $G$. Let $|VG)|=n$, $(v_i,v_j)\in E(G)$  and $\widetilde{G}:=expa(G,(v_i,v_j))$. For $t,a,b\in \R\setminus \{0\}$, define
    \[
        C:=\begin{bmatrix}
            0 & t\\ 
            t & 0
        \end{bmatrix}, \quad  U:=\begin{bmatrix}
            ae_i & be_j
        \end{bmatrix}_{n\times 2}\quad \text{and}\quad B:=A-a_{ij}(e_ie_j^\top + e_je_i^\top).
    \]
    Notice that $B$ is obtained from $A$ by replacing the non-zero entry $a_{ij}$ with zero and keeping everything else as it is. Now, define
    \[
        X:= \begin{bmatrix}
            B & U\\
            U^\top & C
        \end{bmatrix}.
    \]
    Then $X\in S(\widetilde{G})$. Also, since $\det C= - t^2\neq 0$, by Schur complement theorem, we get
    \[
        \det X = \det C \det (B- U C^{-1}U^\top).
    \]
    Observe that $C^{-1}=\frac{1}{t}\begin{bmatrix}
        0&1\\
        1&0
    \end{bmatrix}$, and thus
    \[  
         UC^{-1}U^\top = \frac{ab}{t} (e_ie_j^\top + e_je_i^\top).
    \]
    Choose $a,b,t\in \R\setminus \{0\}$ such that $\frac{ab}{t}=-a_{ij}$, so that $B-UC^{-1}U^\top = A$. Then
    \[
        \det X = \det C \det A = -t^2 \det A\neq 0.
    \]
    Next, we show that all the diagonal entries of $X^{-1}$ are zero. By Lemma~\ref{schur-complement}, 
    \begin{equation}\label{eq:something}
        X^{-1} = \begin{bmatrix}
            A^{-1} & -A^{-1}UC^{-1}\\
            -C^{-1}U^\top A^{-1} & C^{-1} + C^{-1}U^\top A^{-1} U C^{-1}
        \end{bmatrix}.
    \end{equation}
    Notice that, for any $V\in \R^{n\times n}$, we get
    {\renewcommand{\arraystretch}{1.4}\[
        U^\top V U = \begin{bmatrix}
            a^2 e_i^\top Ve_i & ab e_i^\top Ve_j\\
            ab e_j^\top Ve_i & b^2 e_j^\top Ve_j
        \end{bmatrix}.
    \]}
   \noindent Since $A$ yields property (P) for $S(G)$, we know that $A^{-1}$ has zero diagonal. Hence $U^\top A^{-1} U$ has zero diagonal. Since $C^{-1}$ is a scalar times permutation matrix, $C^{-1}U^\top A^{-1} U C^{-1}$ also has zero diagonal. Finally, since $C^{-1}$ has zero diagonal, $C^{-1} + C^{-1}U^\top A^{-1} U C^{-1}$ has zero diagonal. By \eqref{eq:something}, it follows that $X$ yields property (P) for $\widetilde{G}$. This completes the proof.
\end{proof}


Theorem~\ref{expansion} has several potential applications, some of which is presented below.

\begin{definition}
    Consider the following bicyclic graphs.
    \begin{enumerate}[label=\upshape(\roman*)]
        \item (Theta graphs)
            By $\theta(p,q,r)$ we denote a graph obtained by identifying the endpoints of three distinct paths $P_p, P_q$ and $P_r$ (see Figure~\ref{fig:theta}). Since, we are considering only simple graphs, it is clear that at most one among $p,q,r$ is equal to two and others are larger than $2$. The total number of vertices in $\theta(p,q,r)$ is $p+q+r-4$.
            \begin{figure}[H]
            \centering
            \begin{tikzpicture}[scale=0.7]
                \filldraw (0,0) circle (3pt);
                \filldraw (1,0) circle (3pt);
                \filldraw (2,0) circle (3pt);
                \filldraw (3,0) circle (3pt);
                \filldraw (4,0) circle (3pt);
                \filldraw (5,0) circle (3pt);
                \filldraw (1,1) circle (3pt);
                \filldraw (2,1) circle (3pt);
                \filldraw (3,1) circle (3pt);
                \filldraw (4,1) circle (3pt);
                \filldraw (1,-1) circle (3pt);
                \filldraw (2,-1) circle (3pt);
                \filldraw (3,-1) circle (3pt);
                \filldraw (4,-1) circle (3pt);
                \node[anchor=south] at (2.5, 0) {$P_q$};
                \node[anchor=south] at (2.5, -1) {$P_r$};
                \node[anchor=south] at (2.5, 1) {$P_p$};
                
                \draw (0,0) -- (1,0);
                \draw (1,0) -- (2,0);
                
                \draw[dashed] (2,0) -- (3,0);
                \draw (3,0) -- (4,0)-- (5,0);
                \draw (0,0) -- (1,1) -- (2,1);
                \draw[dashed] (2,1) -- (3,1);
                \draw (3,1) -- (4,1) -- (5,0);
                \draw (0,0) -- (1,-1) -- (2,-1);
                \draw[dashed] (2,-1) -- (3,-1);
                \draw (3,-1) -- (4,-1) -- (5,0);
            \end{tikzpicture}
            \caption{Example of  Theta graph}
            \label{fig:theta}
\end{figure}
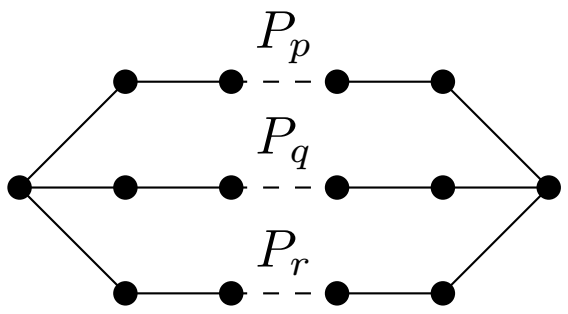
        \item 
            Let $p,r\in \N_{\geq 3}$ and $q\in \N_{\geq 2}$, let $\infty(p,q,r)$ be the graph obtained by attaching one endpoint of $P_q$ to cycle $C_p$ and another endpoint to cycle $C_r$, by means of an edge  (see Figure~\ref{fig:dumbell}). By $\infty(p,1,r)$ we denote the graph obtained by attaching a single vertex to both the cycles $C_p$ and $C_r$. Also, we define $\infty(p,0,r):=C_p\cdot C_r$.
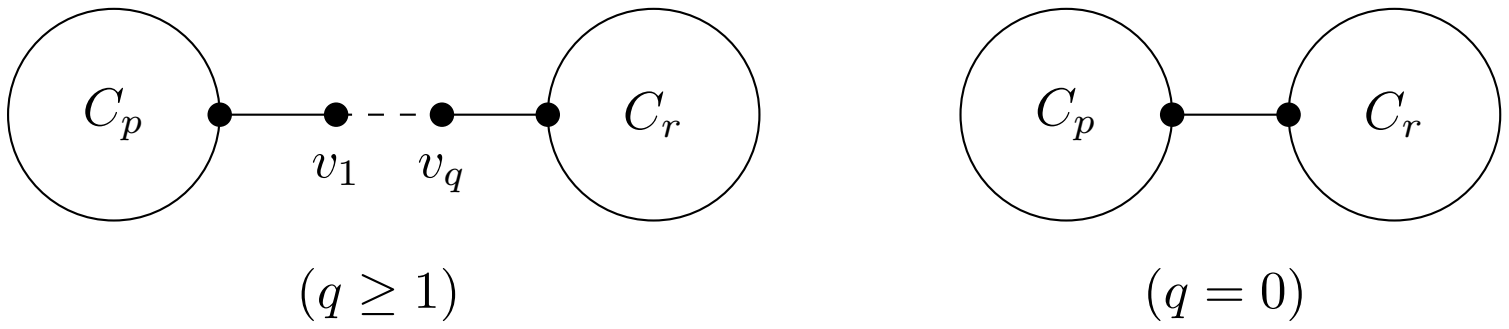
\begin{figure}[H]
    \centering
    \begin{tikzpicture}[scale=0.7]
        \draw (0,0) circle (1);
        \node at (0,0) {$C_p$};
        \filldraw (1,0) circle (3pt);
        
        \draw (1.1,0) -- (2.1,0);
        \node at (2.1,-0.2) [anchor=north] {$v_1$};
        \node at (3.1,-0.2) [anchor=north] {$v_q$};
    
        \filldraw (2.1,0) circle (3pt);
        \draw[dashed] (2.1,0) -- (3.1,0);
        \filldraw (3.1,0) circle (3pt);
        \draw (3.1,0) -- (4.1,0);
        \filldraw (4.1,0) circle (3pt);

        \draw (5.1,0) circle (1);
        \node at (5.1,0) {$C_r$};

        \node at (2.5,-1.7) {($q\geq 1$)};
        \begin{scope}[xshift=9cm]
            \draw (0,0) circle (1);
        \node at (0,0) {$C_p$};

        \filldraw (1,0) circle (3pt);
        
        \draw (1.1,0) -- (2.1,0);
        
        \filldraw (2.1,0) circle (3pt);
        \draw (3.1,0) circle (1);
        \node at (3.1,0) {$C_r$};
        \node at (1.5,-1.7) {($q=0$)};
        \end{scope}
    \end{tikzpicture}
    \caption{Examples for $\infty(p,q,r)$}
    \label{fig:dumbell}
\end{figure}
\item 
    For $p,q\in \N_{\geq 3}$, let $\infty(p,q)$ be the graph obtained by identifying a vertex of $C_p$ with a vertex of $C_q$.
        \begin{figure}[H]
    \centering
    \begin{tikzpicture}[scale=0.7]
        \draw (0,0) circle (1);
\node at (0,0) {$C_p$};
\draw (2,0) circle (1);
\node at (2,0) {$C_q$};
\filldraw (1,0) circle (3pt);
\node at (0.6, -0.35) {};
\node at (1.4, -0.35) {};
    \end{tikzpicture}
    \caption{Example for $\infty(p,q)$}
    \label{fig:placeholder}
\end{figure}
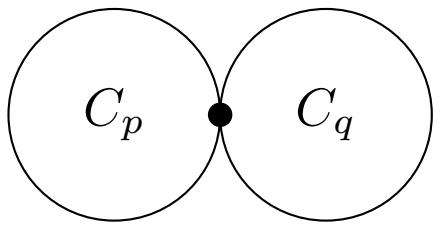
    \end{enumerate}
            
\end{definition}

In \cite{howlader2026pvertexproblembasebicyclic}, the graphs $\infty(p,q,r)$, $\infty(p,q)$ and $\theta(p,q,r)$ were investigated to establish  necessary and sufficient conditions on their parameters for the respective graphs to have property (P). In what follows, we employ Theorem~\ref{expansion} to establish the corresponding sufficient conditions through alternative proofs that are considerably shorter and more elementary than those in \cite{howlader2026pvertexproblembasebicyclic}.

\begin{theorem}\label{thm:theta}
    If at least one among $p,q,r$ is even, then $\theta(p,q,r)$ has property (P).
\end{theorem}
\begin{proof}
    There are three cases to consider.
    \begin{enumerate}
        \item [Case 1:]
            All three are even. In this case, $\theta(p,q,r)$ is a bipartite graph with a perfect matching. Hence, by Theorem~\ref{prop:useful}\ref{bipartite-matching-sharma}, it has property (P).
        \item [Case 2:]
            Exactly one is even. Without loss of generality, assume that $q$ is even and $p,r$ are odd. Consider the base case: $p=r=3$ and $q=2$ (see Figure~\ref{fig:theta-base} below). 
            \begin{figure}[H]
                \centering
                \begin{tikzpicture} [scale=0.7]
                    \filldraw (0,0) circle (3pt) node [anchor=north] {$v_3$};
                    \filldraw (1,1) circle (3pt) node [anchor=west] {$v_4$};
                    \filldraw (0,2) circle (3pt) node [anchor=south] {$v_1$};
                    \filldraw (-1,1) circle (3pt) node [anchor=east] {$v_2$};
                    \draw[thick] (0,0)--(1,1)--(0,2)--(-1,1)--(0,0);
                    \draw[thick] (-1,1)--(1,1);
                \end{tikzpicture}
                \caption{$\theta(3,2,3)$}
                \label{fig:theta-base}
            \end{figure}
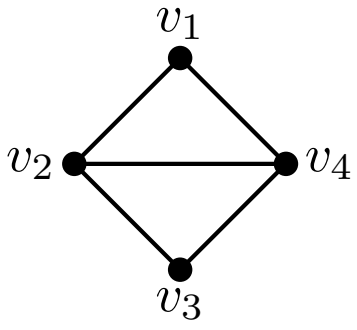
            If $\theta(3,2,3)$ has property (P), then, by Theorem~\ref{expansion}, it follows that $\theta(3+2k_1, 2+2k_2, 3+2k_3)$ has property (P) for any $k_1,k_2,k_3\in \N$. Consider the following invertible matrix $A\in S(\theta(3,2,3))$ and its inverse.
            \[
                A=\begin{bmatrix}
                    0& -1 &0&1\\
                    -1&4&2&-3\\
                    0& 2& 0& -1\\
                    1&-3& -1& 2
                \end{bmatrix}, \qquad A^{-1} = \begin{bmatrix}
                    0&1&1&2\\
                    1&0&1&0\\
                    1&1&0&1\\
                    2&0&1&0
                \end{bmatrix}.
            \]
            Since $A^{-1}$ has zero diagonal, $A$ yields property (P) for $\theta(3,2,3)$.
        \item [Case 3:]
            Exactly two are even. Without loss of generality, assume that $p,q$ are even and $r$ is odd. Consider the base case: $p=4,~ q=2$ and $r=3$, so that $\theta(p,q,r)$ has $5$ vertices (see Figure~\ref{fig:theta-base-2} below). 
            
        If $\theta(4,2,3)$ has property (P), then, by Theorem~\ref{expansion}, we get $\theta(4+2k_1, 2+2k_2, 3+2k_3)$ has property (P) for every $k_1,k_2,k_3\in \N$. Consider the following matrix $A\in S(\theta(4,2,3))$:\\
        \begin{minipage}{0.5\textwidth}
                \[ B=\begin{bmatrix}
                    -1&-4& 0& 5& 1\\
                    -4 & 0&2&0&0\\
                    0&2&0&-2&0\\                   
                    5&0&-2&-1&1\\
                    1&0&0&1&-1
        \end{bmatrix},
            \]
            \end{minipage}
            \begin{minipage}{0.5\textwidth}
                \begin{figure}[H]
                \centering
                \begin{tikzpicture}[scale=0.7]
                \node[anchor=east] at (-1,0) {$G(B)=$};
                \filldraw (0,0) circle (3pt) node[anchor=east] {$v_1$};
            
                \filldraw (3,0) circle (3pt) node[anchor=west] {$v_4$};
                \filldraw (1,1) circle (3pt) node[anchor=south] {$v_2$};
                \filldraw (2,1) circle (3pt) node[anchor=south] {$v_3$};
                \filldraw (1.5,-1) circle (3pt) node[anchor=south] {$v_5$};       
                \draw[thick](0,0) -- (3,0);
                \draw[thick] (0,0) -- (1,1) -- (2,1)--(3,0);
                \draw[thick] (0,0)--(1.5,-1)--(3,0);
                \end{tikzpicture}
                \caption{$\theta(4,2,3)$}
                \label{fig:theta-base-2}
            \end{figure}
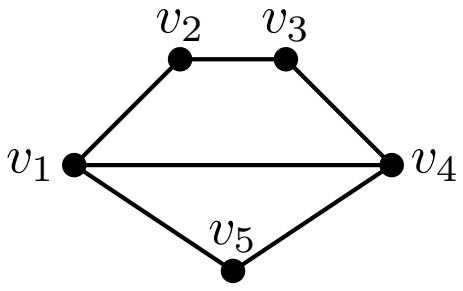
            \end{minipage}\\
            
            It is straightforward to verify that
            {\renewcommand{\arraystretch}{1.5}\[
            B^{-1} =\frac{1}{2}\begin{bmatrix}
                0 & 1 & 0 & 1 & 1\\
                1 & 0 & 3 & 0 & 1\\
                0 & 3& 0 & 2 & 2\\
                1 & 0 & 2 & 0 & 1\\
                1 & 1 & 2 & 1 & 0
            \end{bmatrix}
            \]}
            Since $B^{-1}$ has zero diagonal, it follows that $B$ yields property (P).
    \end{enumerate}
    This completes the proof.
\end{proof}

\begin{theorem}\label{thm:infty(p,q)}
    If at least one among $p$ and $q$ is odd, then $\infty(p,q)$ has property (P).
\end{theorem}
\begin{proof}
    By Theorem~\ref{expansion}, it is enough to consider the following two base cases: $\infty(3,3)$ and $\infty(4,3)$. We give explicit matrices for both $\infty(3,3)$ and $\infty(4,3)$.
    \begin{enumerate}[label=\upshape(\roman*)]
        \item 
            Consider the following matrix $A\in S(\infty(3,3))$, where $v_1$ is the common vertex to both the cycles $v_1-v_2-v_3-v_1$ and $v_1-v_4-v_5-v_1$:\\
            \begin{minipage}{0.5\textwidth}
                \[
                A:=\begin{bmatrix}
                    3&1&-1&1&1\\
                    1&1&1&0&0\\
                    -1&1&1&0&0\\
                    1&0&0&0&1\\
                    1&0&0&1&0
                \end{bmatrix},
            \]
            \end{minipage}
            \begin{minipage}{0.5\textwidth}
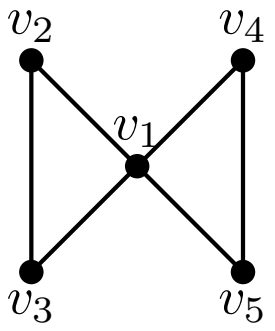
                \begin{figure}[H]
                    \centering
                    \begin{tikzpicture}[scale=0.7]
                        \node[anchor=east] at (-0.7,1) {$G(A)=$};
                        \filldraw (0,0) circle (3pt) node[anchor=north] {$v_3$};
                        \filldraw (0,2) circle (3pt) node[anchor=south] {$v_2$};
                        \filldraw (1,1) circle (3pt) node[anchor=south] {$v_1$} ;
                        \filldraw (2,0) circle (3pt) node[anchor=north] {$v_5$};
                        \filldraw (2,2) circle (3pt) node[anchor=south] {$v_4$};
                        \draw[thick] (0,0)--(0,2)--(1,1)--(0,0);
                        \draw[thick] (1,1)--(2,0)--(2,2)--(1,1);
                    \end{tikzpicture}
                    \label{fig:placeholder}
                \end{figure}
            \end{minipage}\\
            Then, by a simple calculation, we can verify that 
            \[
                A^{-1} = \frac{1}{2}\begin{bmatrix}
                    0&1&-1&0&0\\
                    1&0&1&-1&-1\\
                    -1&1&0&1&1\\
                    0&-1&1&0&2\\
                    0&-1&1&2&0
                \end{bmatrix}.
            \]
            Since $A^{-1}$ has zero diagonal, it follows that $A$ yields property (P).
        \item 
            Similarly, consider the following matrix $B\in S(\infty(4,3))$, where $v_1$ is the common vertex to both the cycles $v_1-v_2-v_3-v_4-v_1$ and $v_1-v_5-v_6-v_1$:\\
            
            \begin{minipage}{0.5\textwidth}
                \[
                B:=\begin{bmatrix}
                4&1&0&1&1&1\\
                1&1&1&0&0&0\\
                0&1&2&1&0&0\\
                1&0&1&1&0&0\\
                1&0&0&0&0&1\\
                1&0&0&0&1&0
            \end{bmatrix},
           \] 
            \end{minipage}
            \begin{minipage}{0.5\textwidth}
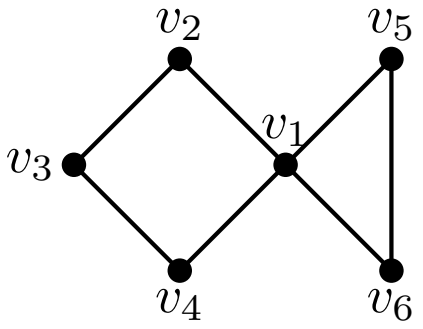
                \begin{figure}[H]
                    \centering
                    \begin{tikzpicture}[scale=0.7]
                        \node[anchor=east] at (-2,1) {$G(B)=$};
                        \filldraw (0,0) circle (3pt) node[anchor=north] {$v_4$};
                        \filldraw (0,2) circle (3pt) node[anchor=south] {$v_2$};
                        \filldraw (-1,1) circle (3pt) node[anchor=east] {$v_3$};
                        \filldraw (1,1) circle (3pt) node[anchor=south] {$v_1$} ;
                        \filldraw (2,0) circle (3pt) node[anchor=north] {$v_6$};
                        \filldraw (2,2) circle (3pt) node[anchor=south] {$v_5$};
                        \draw[thick] (0,0)--(-1,1)--(0,2)--(1,1)--(0,0);
                        \draw[thick] (1,1)--(2,0)--(2,2)--(1,1);
                    \end{tikzpicture}
                    \label{fig:placeholder}
                \end{figure}
            \end{minipage}\\
            
           Notice that, 
           \[
                B^{-1} =
                    \frac{1}{2} \begin{bmatrix}
                        0&1&-1&1&0&0\\
                        1&0&1&-2&-1&-1\\
                        -1&1&0&1&1&1\\
                        1&-2&1&0&-1&-1\\
                        0&-1&1&-1&0&2\\
                        0&-1&1&-1&2&0
                    \end{bmatrix}
           \]
           Since $B^{-1}$ has zero diagonal, it follows that $B$ yields property (P).
    \end{enumerate}    
    This completes the proof.
\end{proof}

\begin{theorem}\label{thm:infty(p,q,r)}
    Consider the graph $\infty(p,q,r)$ for some $p,r\in \N_{\geq 3}$ and  $q\in \N\cup \{0\}$ such that either of the following holds.
    \begin{enumerate}[label=\upshape(\roman*)]
        \item 
            $q$ is odd and at least one among $p,r$ is odd;
        \item 
            $q$ is even.
    \end{enumerate}
     Then $\infty(p,q,r)$ has property (P).    
\end{theorem}
\begin{proof}
    Notice that $\infty(p,0,r)=C_p\cdot C_r$. 
    Thus, by Theorem~\ref{prop:useful}\ref{cdot-sharma}, $\infty(p,0,r)$ has property (P), and hence, by Theorem~\ref{expansion}, $\infty(p, q, r)$ has property (P) for every even $q\in \N$. 
    Now, let $q=2m+1$ for some $m\in \N$ and at least one among $p,r$ be odd. Without loss of generality, let $p$ be odd. Consider the base case: $\infty(p, 1, r)$ with $p$ being odd and $r\in \N$. Then $\infty(p,1,r)=H\cdot C_r$, where $H:=C_p\centerdot P_1$. Since $p$ is odd, $H$ admits a perfect matching, and hence has  property (P) by Proposition~\ref{unicyclic-iff}.
    Since $C_r$ also has property (P), it follows, by Theorem~\ref{prop:useful}\ref{cdot-sharma}, that $\infty(p,1,r)$ has property (P). 
    Therefore, by Theorem~\ref{expansion}, $\infty(p, 1+2m=q, r)$ has property (P).
\end{proof}


\section{Sufficient conditions ensuring the validity of weak EP-conjecture}\label{sec:weak-PR}

In this section, we investigate the weak EP-Conjecture. We begin by establishing a sufficient matrix theoretic condition.
\begin{theorem}\label{thm::general}
    Let $G$ be an incomplete graph on $n$ vertices with a perturbation edge $(v_i,v_j)$ and let $G_+:= G + (v_i,v_j)$. Let $A\in S(G)$ be invertible and set $X=[x_{ij}]:=A^{-1}$. For $t\in \R\setminus \{0\}$, the matrix 
    \[
        B:= A + t (e_ie_j^\top + e_j e_i^\top)\in S(G_+)
    \]
    yields property (P) if and only if the following conditions hold.
     \begin{enumerate}[label=\upshape(\roman*)]
        \item 
            $\alpha:=(1+tx_{ij})^2 - t^2 x_{ii}x_{jj}\neq 0$.
        \item 
            For every $k\in N_n$, one has
            \[
                \alpha x_{kk} + t^2 (x_{jj} x_{ki}^2 +  x_{ii}x_{kj}^2 ) -2t(1+tx_{ij}) x_{ki}x_{kj} = 0 
            \]
    \end{enumerate}
\end{theorem}
\begin{proof}
    It is clear that $B\in S(G_+)$. Set 
    \[
        U:=\begin{pmatrix}
        e_i & e_j
    \end{pmatrix}_{n\times 2}\quad \text{and}\quad C:=\begin{bmatrix}
        0 & 1\\
          1 & 0
    \end{bmatrix}.
\]
Then, $e_ie_j^\top + e_j e_i^\top = UCU^\top$. Set $X=A^{-1}$. Then, by Lemma~\ref{Matrix-determinant-lemma}(i), we get 
\begin{align*}
    \det B =\det (A + t UCU^\top)= \det A \det (I_2 + t U^\top XUC).
\end{align*}
Observe that $U^\top X U = \begin{bmatrix}
    x_{ii} & x_{ij}\\
    x_{ij} & x_{jj}
\end{bmatrix}$. Hence, 
\begin{equation}\label{eq:detB}
    \det B= \det A \det \begin{bmatrix}
        1+tx_{ij} & tx_{ii}\\
        t x_{jj} & 1+tx_{ij}
    \end{bmatrix} = \alpha \det A,
\end{equation}
where $\alpha:= (1+tx_{ij})^2 - t^2 x_{ii}x_{jj}$.
Thus, $\det B\neq 0$ if and only if $\alpha\neq 0$. Now, assuming that $\alpha\neq 0$,
by Lemma~\ref{Matrix-determinant-lemma}(ii), we get
\begin{align*}
    B^{-1} &= A^{-1}-  tA^{-1}UC (I_2 + tU^\top A^{-1}UC)^{-1} U^\top A^{-1} \\
    &= X - \frac{t}{\alpha} X UC \begin{bmatrix}
        1+tx_{ij} & -tx_{ii}\\
        -tx_{jj} & 1+t x_{ij}
    \end{bmatrix}  U^\top X\\
    & =X - \frac{t}{\alpha} X U \begin{bmatrix}
        -tx_{jj} & 1+t x_{ij}\\
        1+tx_{ij} & -tx_{ii}
    \end{bmatrix}  U^\top X
\end{align*}
Hence,
\begin{align}
 B^{-1}_{kk}&= e_k^\top \left(X - \frac{t}{\alpha} X U \begin{bmatrix}
        -tx_{jj} & 1+t x_{ij}\\
        1+tx_{ij} & -tx_{ii}
    \end{bmatrix}  U^\top X\right) e_k \notag\\
    B^{-1}_{kk}&= x_{kk} - \frac{t}{\alpha} e_k^\top X \left(-tx_{jj} e_ie_i^\top - tx_{ii} e_je_j^\top + (1+tx_{ij}) (e_ie_j^\top + e_je_i^\top) \right) Xe_k \notag\\ 
    &=x_{kk} - \frac{t}{\alpha} (-tx_{jj} x_{ki}^2 - tx_{ii}x_{kj}^2 + 2(1+tx_{ij}) x_{ki}x_{kj}). \notag
\end{align}
Hence, $B^{-1}_{kk}=0$ if and only if 
\[
    \alpha x_{kk} + t^2 (x_{jj} x_{ki}^2 +  x_{ii}x_{kj}^2 ) -2t(1+tx_{ij}) x_{ki}x_{kj} = 0 
\]
This completes the proof.
\end{proof}
The following result serves as a useful special case of Theorem~\ref{thm::general}.
\begin{theorem}\label{thm:inverse-charac}
    Let $G$ be a graph on $n$ vertices and $A\in S(G)$ yields property (P) for $G$. Let $(v_i,v_j)$ be a perturbation edge of $G$ such that the vertices $v_i$ and $v_j$ have no common neighbours in $G(A^{-1})$. Then the graph $G_+:=G+(v_i,v_j)$ also has property (P). 
\end{theorem}
\begin{proof}
    Let $A\in S(G)$ yield property (P), and set $X=[x_{ij}]:=A^{-1}$. Then, for every $k\in \N_n$, we get $x_{kk}=0$. Since $v_i$ and $v_j$ have no common neighbour in $G(X)$, it follows that $x_{ki}x_{kj}=0$ for every $k\in \N_n$. Thus, by choosing $t\in \R\setminus\{0\}$ such that $(1+tx_{ij})\neq 0$, Theorem~\ref{thm::general} guarantees that $B:=A+t (e_ie_j^\top + e_je_i^\top)$ yields property (P).
\end{proof}

As an immediate application of Theorem~\ref{thm:inverse-charac}, we get the following result, which recovers \cite[Theorem 5.3]{SHARMA2025}.

\begin{proposition}
    If $G$ and $H$ have property (P), then so does $G\cdot H$.
\end{proposition}
\begin{proof}
    We know, by Proposition~\ref{connected_comp_P}, that $G\cup H$ has property (P). Let $v_i\in V(G)$ and $v_j\in V(H)$, then $(v_i,v_j)$ is a perturbation edge of $G\cup H$. Every $A\in S(G\cup H)$ has the form $A=A_1\oplus A_2$ where
    $A_1\in S(G)$ and $A_2\in S(H)$. Hence, if $A$ is invertible, then it follows that $A^{-1}=A_1^{-1}\oplus A_2^{-1}$, so that the vertices $v_i$ and $v_j$ have no common neighbour in $G(A^{-1})$, as well. Therefore, by Theorem~\ref{thm:inverse-charac}, 
    \[  
        (G\cup H)_+:=(G\cup H)+(v_i,v_j)=G\cdot H
    \]
    has property (P).
\end{proof}
Although the hypothesis of Theorem~\ref{thm::general} may appear rather artificial at first glance, it is, in fact, not particularly restrictive. 
In Section~\ref{application}, we show that this hypothesis is satisfied by all paths and all bipartite graphs with perfect matching. Further, if one proves that every graph $G$ having property (P) admits a matrix $A\in S(G)$ that satisfies condition of Theorem~\ref{thm::general}, then one proves the weak EP-conjecture. In view of this, we pose the following open problem.

\begin{prob}\label{prob}
    Characterize graphs $G$ such that there exists a perturbation edge $(v_i,v_j)$, an invertible matrix $A\in S(G)$ and $t\in \R\setminus \{0\}$ that satisfy following conditions:
    \begin{enumerate}[label=\upshape(\roman*)]
        \item 
            For $X=[x_{ij}]:=A^{-1}$, $\alpha:=(1+tx_{ij})^2 - t^2x_{ii}x_{jj}\neq 0$.
         \item 
            For every $k\in N_n$, one has
            \[
                \alpha x_{kk} + t^2 (x_{jj} x_{ki}^2 +  x_{ii}x_{kj}^2 ) -2t(1+tx_{ij}) x_{ki}x_{kj} = 0. 
            \]
    \end{enumerate}
\end{prob}

\begin{remark}\label{prob-implies-sol}
    Suppose $G$ admits a solution to Problem~\ref{prob} with the perturbation edge $(v_i,v_j)$, $t\in \R\setminus \{0\}$ and nonsingular $A\in S(G)$. Then, by Theorem~\ref{thm::general}, $B:=A + t(e_ie_j^\top +e_je_i^\top)$ yields property (P) for $G_+:=G+(v_i,v_j)$. Thus, weak EP-conjecture is valid for the graphs that admit a solution to Problem~\ref{prob}.
\end{remark}



We also note the following particular case where the weak EP-conjecture holds valid.
\begin{proposition}
    Let $G$ be a graph and $(v_i,v_j)$ be a perturbation edge, where either $v_i$ or $v_j$ is adjacent to a pendant vertex. Let $G_+:=G+(v_i,v_j)$. Then, $G$ has property (P) if and only if $G_+$ has property~(P).
\end{proposition}
\begin{proof}
    Without loss of generality, suppose $v_i$ is a neighbour to a pendant vertex, say $v$. Notice that $v$ is also a pendant vertex in $G_+$ with the same neighbour $v_i$. Hence, By Theorem~\ref{theorem:path-attachement}\ref{path-attachement:item(i)}, we know
    \begin{center}
        $G$ has property (P) if and only if $G\setminus \{v_i,v\}$ has property (P).
\end{center}
Also,
\begin{center}
    $G_+$ has property (P) if and only if $G_+\setminus \{v_i,v\}$ has property (P).
\end{center}
Since $G\setminus \{v_i,v\} = G_+\setminus \{v_i,v\}$, the result follows.
\end{proof}

\section{Graphs admitting an affirmative answer to Problem~\ref{prob}}\label{application}

In this section, we show that $P_n$ with $n\geq 3$ and every incomplete bipartite graph with a perfect matching admit a solution to Problem~\ref{prob}. 
\begin{theorem}\label{prob-bipartite}
    Every incomplete bipartite graph having a perfect matching admits a solution to Problem~\ref{prob}.
\end{theorem}
\begin{proof}
    Let $G$ be a bipartite graph on $2n$ vertices that admits a perfect matching. Let $U$ and $V$ be the partition of $V(G)$. Label the vertices of $G$ such that 
    \[
        V(G) = \{u_1,\ldots, u_n, v_1, \ldots, v_n\},
    \]
    where $U=\{u_1,\ldots, u_n\}$, $V=\{v_1,\ldots, v_n\}$ and $M:=\{(u_i,v_i)\mid i\in \N_n\}$ is a perfect matching in $G$.
    Consider the block matrix $A$ of the following form:
    \begin{equation}\label{eq:A}
        A=\begin{bmatrix}
            0 & B\\
            B^\top & 0
        \end{bmatrix},
    \end{equation}
   where $B:=tI_n + C$ with $t\neq 0$ and  
    \[
        C_{ij}:=\begin{cases}
            0, & \text{if $i=j$ or $(u_i,v_j)\notin E(G)$},\\
            1, & (u_i,v_j)\in E(G).
        \end{cases}   
    \]
    The existence of $A$ as in \eqref{eq:A} is guaranteed due to the perfect matching $M$. The diagonal entries of $B$ corresponds to the matching edges of $M$, and hence are all non zero. Thus, $A\in S(G)$ and $\det A = (-1)^n (\det B)^2$. Observe that 
    \[
        \det B = \prod_{i=1}^n (t+\lambda_i),
    \]
    where $\{\lambda_i\mid 1\leq i\leq n\}$ are eigenvalues of $C$. Choose any $t\in \R\setminus \{0,-\lambda_1,\ldots,-\lambda_n\}$ so that $\det B\neq 0$, and hence $\det A\neq 0$. Set $X=[x_{ij}]:=A^{-1}$. In that case, we get 
   \begin{equation}\label{eq:X}
        X=\begin{bmatrix}
            0&(B^{-1})^\top\\
            B^{-1} & 0
        \end{bmatrix}.
    \end{equation}
    From \eqref{eq:X}, it is clear that $x_{kk}=0$ for every $k\in \N_{2n}$, proving that $G$ has property (P). Particularly, $A$ yields property (P) for $G$.
    
    Notice that, $G(X)$ is also a bipartite graph with the same vertex partition as of $A$. Let  $u_i\in U$ and $v_j\in V$ be such that $(u_i,v_j)$ is a perturbation edge of $G$. Since $G$ is incomplete, such an edge exists. Then $u_i$ and $v_j$ do not have a common neighbour in $G(A^{-1})$. Hence, we get $x_{ki}x_{kj}=0$ for every $k\in \N_{2n}$. We already showed that $x_{kk}=0$ for every $k$. Choose $t\in \R\setminus \{0,-\lambda_1,\ldots,-\lambda_n\}$ such that, in addition,  $(1+tx_{ij})\neq 0$. Then $A$ satisfies every condition of Problem~\ref{prob}. This completes the proof.
\end{proof}

\begin{remark}
The following observations are pertinent.
\begin{enumerate}[label=\upshape(\roman*)]
    \item 
        Notice that, in Theorem~\ref{prob-bipartite}, we first establish that every bipartite graph $G$ with a perfect matching admits $A\in S(G)$ that yields property (P). This provides an alternative and relatively elementary proof of \cite[Theorem~3.1]{SHARMA2025}. 
    \item 
        Moreover, we show that if $G$ is an incomplete bipartite graph with a perfect matching, then every perturbation edge $(v_i, v_j)$, where $v_i,v_j$ belong to the different vertex partitions, gives rise to a solution to Problem~\ref{prob}. By Remark~\ref{prob-implies-sol}, this ensures the validity of weak EP-conjecture for incomplete bipartite graphs admitting a perfect matching.
\end{enumerate}    
\end{remark}


\begin{theorem}\label{prob-path}
    For every $n\geq 3$, $P_n$ gives an affirmative answer to Problem~\ref{prob}.
\end{theorem}
\begin{proof}
    If $n$ is even, then $P_n$ is a bipartite graph with a perfect matching, hence we are done. Let $n$ be odd. We provide an explicit construction of a matrix $A\in S(P_n)$ that satisfies all the conditions mentioned in Problem~\ref{prob}. 
    Let $A_n$ denote the adjacency matrix of path $P_n$. We know that the eigenvalues of $A$ are 
    \[
        \lambda_k = 2 \cos\left(\frac{k\pi}{n+1}\right), \quad k=1,2,\ldots,n.
    \]
    Hence $P_n$ and $P_{n-1}$ can never share an eigenvalue. Now, let $\lambda\neq 0$ be an eigenvalue of $A_{n-1}$, and define $A:=A_n -\lambda I$. It is clear that $A\in S(P_n)$ and $\det A\neq 0$. Also, since $A(1)=A(n)=A_{n-1}-\lambda I$ and $\lambda$ is an eigen value of $A_{n-1}$, we get $\det A(1)=\det A(n)=0$. Set $X=[x_{ij}]:=A^{-1}$ and choose $i=1$ and $j=n$, i.e., consider the perturbation edge $(v_1,v_n)$. Notice that the matrix $A(1|n)$, obtained by removing first row and last column from $A$, is an upper triangular invertible matrix. Hence $x_{1n}\neq 0$. By \cite[Theorem 5]{KLEIN1982109}, we know that
    \begin{equation}\label{eq:Kranthi}
        x_{kk}x_{1n}=x_{1k}x_{kn} \qquad \forall k\in \N_n.
    \end{equation}
    Choose $t:=\frac{1}{x_{1n}}$. Then $\alpha:=(1+tx_{1n})^2=4$, and 
    \[
        \alpha x_{kk} - 2t(1+tx_{1n}) x_{k1}x_{kn} =  4 x_{kk} - \frac{4}{x_{1n}} x_{k1}x_{kn} =0.
    \]   
    Hence $A$ satisfies all the condition of Problem~\ref{prob}. This completes the proof.
\end{proof}
\begin{remark}
    The condition in \eqref{eq:Kranthi} is referred by \cite{KLEIN1982109} as {\it treediagonal property}. This property is particularly interesting for matrix theorist studying inverse sparsity matrices and their associated graphs, see, for e.g. \cite{Encinas22112026, PRATIHAR2026}.
\end{remark}

As an immediate consequence of Theorem~\ref{prob-path} and Remark~\ref{prob-implies-sol}, we get the following result, which recovers \cite[Theorem 4.2]{And}.
\begin{corollary}\label{thm:c_n-has-P}
    Every cycle $C_n$ on $n\geq 3$ vertices has property (P).
\end{corollary}
\section{Evidence supporting the EP-conjecture}\label{evidence}
In this section, we establish the validity of EP-conjecture for trees and unicyclic graphs. Since the edge-one perturbations of unicyclic graphs are bicyclic graphs, we use the results from Section~\ref{sec:expa} in this section. We first note a few useful observations. 

\begin{remark}\label{rem:hathat}
    Let $G$ be a graph and $G_+:=G+(v_i,v_j)$ for some perturbation edge $(v_i,v_j)$. If $G_+$ has a pendant path, then the same path is also a pendant path in $G$. Hence, $\widehat{G_+}\setminus \{(v_i,v_j)\})$ is obtained by successively removing pendant paths from $G$. Hence, 
    \[
    \widehat{G}=\widehat{H}, \quad\text{where} \quad H:=\widehat{G_+}\setminus \{(v_i,v_j)\}.
    \]
\end{remark}
\begin{figure}[H]
    \centering
    \begin{tikzpicture}[scale=0.7]
        \filldraw (0,0) circle (3pt);
        \filldraw (1,0) circle (3pt);
        \filldraw (1,1) circle (3pt);
        \filldraw (0,1) circle (3pt);
        \filldraw (2,0) circle (3pt);
        \filldraw (3,0) circle (3pt);
        \filldraw (2,1) circle (3pt);
        \filldraw (2,2) circle (3pt);
        \draw[thick] (1,0)--(2,0)--(3,0);
        \draw[thick] (0,0)--(1,0)--(1,1)--(0,1)--(0,0);
        \draw[thick] (1,1)--(2,1)--(2,2);

        \node[anchor=north] at (1,-0.5) {$G$};
        \begin{scope}[xshift=5cm]
             \filldraw (0,0) circle (3pt);
        \filldraw (1,0) circle (3pt);
        \filldraw (1,1) circle (3pt);
        \filldraw (0,1) circle (3pt);
        \filldraw (2,0) circle (3pt);
        \filldraw (3,0) circle (3pt);
        \filldraw (2,1) circle (3pt);
        \filldraw (2,2) circle (3pt);
        \draw[thick] (1,0)--(2,0)--(3,0);
        \draw[thick] (0,0)--(1,0)--(1,1)--(0,1)--(0,0);
        \draw[thick] (1,1)--(2,1)--(2,2);
        \draw[thick, red] (1,1)--(2,2);

        \node[anchor=north] at (1,-0.5) {$G_+$};

        \begin{scope}[xshift=5cm]
        \filldraw (0,0) circle (3pt);
        \filldraw (1,0) circle (3pt);
        \filldraw (1,1) circle (3pt);
        \filldraw (0,1) circle (3pt);
        \filldraw (2,1) circle (3pt);
        \filldraw (2,2) circle (3pt);
        \draw[thick] (0,0)--(1,0)--(1,1)--(0,1)--(0,0);
        \draw[thick] (1,1)--(2,1)--(2,2);
        \draw[thick, red] (1,1)--(2,2);

        \node[anchor=north] at (1,-0.5) {$\widehat{G_+}$};
        \begin{scope}[xshift=4cm]
             \filldraw (0,0) circle (3pt);
        \filldraw (1,0) circle (3pt);
        \filldraw (1,1) circle (3pt);
        \filldraw (0,1) circle (3pt);
        \filldraw (2,1) circle (3pt);
        \filldraw (2,2) circle (3pt);
        \draw[thick] (0,0)--(1,0)--(1,1)--(0,1)--(0,0);
        \draw[thick] (1,1)--(2,1)--(2,2);
        \node[anchor=north] at (1,-0.5) {${\widehat{G_+}\setminus \{(v_i,v_j)\}}$};
        \begin{scope}
            \begin{scope}[xshift=4cm]
             \filldraw (0,0) circle (3pt);
        \filldraw (1,0) circle (3pt);
        \filldraw (1,1) circle (3pt);
        \filldraw (0,1) circle (3pt);
        \draw[thick] (0,0)--(1,0)--(1,1)--(0,1)--(0,0);
        \node[anchor=north] at (1,-0.5) {$\widehat{G}$};
        \end{scope}
        \end{scope}
        \end{scope}
        \end{scope}
        \end{scope}
    \end{tikzpicture}
    \caption{An example illustrating Remark~\ref{rem:hathat}}
    \label{fig:placeholder}
\end{figure}
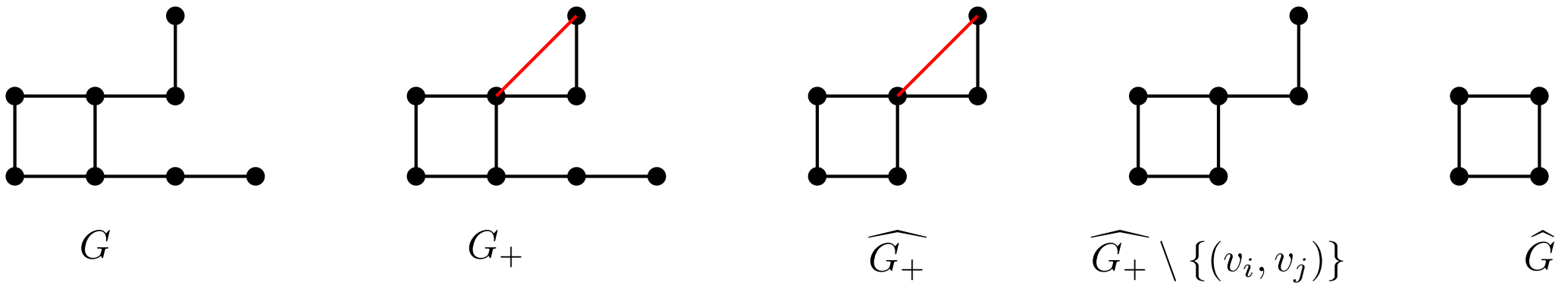

\begin{lemma}\label{rem:matching}
    Let $G$ be a graph. Then the following statements hold.
    \begin{enumerate}[label=\upshape(\roman*)]
        \item \label{item-1}
            $G$ has a perfect matching if and only if $\widehat{G}$ has a perfect matching.
        \item \label{item-2}
            $G$ has perfect matching if and only if $\mathcal{R}_G$ has a perfect matching.
        \item \label{item-3}
            If $G$ has a perfect matching, then so does $G_+$.
    \end{enumerate}
\end{lemma}
\begin{proof}
    \ref{item-1}: Let $n\in \N$ be even. Let $G=H\centerdot P_n$ for some $n$ even. It suffices to show that $G$ has a perfect matching if and only if $H$ has a perfect matching. Let $M\subseteq E(G)$ be a perfect matching. Then $E(P_n)\subseteq M$, so that $M\setminus E(P_n)$  forms a perfect matching of $H$. Similarly, if $U\subseteq E(H)$ is a perfect matching, then $U\cup E(P_n)\subseteq E(H\centerdot P_n)$ forms a perfect matching.

    \ref{item-2}: Let $v_1, \ldots, v_n$ be pendant vertices of $G$ and $u_1,\ldots, u_n$ be their respective neighbours. If $G$ has a perfect matching $M\subseteq E(G)$, then $I:=\{(u_i,v_i)\mid 1\leq i\leq n\}\subseteq M$. Hence $M\setminus I$ forms a perfect matching for $\mathcal{R}_G$. Similarly, if $U\subseteq E(\mathcal{R}_G)$ is a perfect matching, then $U\cup I$ forms a perfect matching for $G$.

    \ref{item-3}: Since no edge is deleted in the process $G\to G_+$, if $M\subseteq E(G)$ is a perfect matching of $G$, then the same set $M$ forms a perfect matching of $G_+$.
\end{proof}

\subsection{The case of trees}

We know that an edge-one perturbation of a tree is a unicyclic graph (see, for e.g., Figure~\ref{fig:tree-edge}). In the proof of \cite[Theorem~6.1]{HOWLADER202574}, they considered a unicyclic graph $G$ and obtained all the possibilities for $\widehat{G}$. First, we note this result in the following lemma, and include a proof for the sake of completeness.

\begin{lemma}\label{lem:Unicycic-hat}
    Let $G$ be a unicyclic graph with the unique cycle $C_k$. Then exactly one of the following is true.
    \begin{enumerate}[label=\upshape(\roman*)]
        \item 
            $\widehat{G}=C_k$.
        \item 
            $\widehat{G}=C_k\odot_m P_1$ for some $m\in \N_k$.
        \item 
            $\widehat{G}$ is an antenna graph.
    \end{enumerate}
\end{lemma}
\begin{proof}
    Let $\{v_1,\ldots, v_k\}$ denotes the vertices of $G$ corresponding to the unique cycle $C_k$. Let $T_1, \ldots, T_k$ be rooted trees with distinct roots $v_1, \ldots, v_k$, respectively, that share no vertices with each other and intersect $V(C_k)$ only at their respective roots. 
    This is the general structure of any unicyclic graph. 
    
    Suppose that $\widehat{G}\neq C_k$  and $\widehat{G}\neq C_k\odot_m P_1$ for any $m\in \N_k$.  Then, there exists at least one vertex $v_l$ such that, in the graph $\widehat{G}$, either $v_l$ has more than one pendant vertices attached to it; or there exists a path $P$ of length at least two that intersect $C_k$ only at vertex $v_l$.
    For example:
    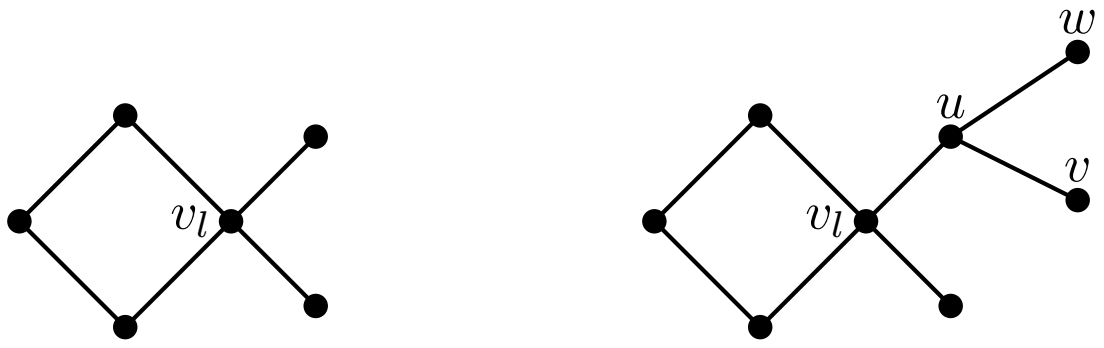
\begin{figure}[H]
        \centering
        \begin{tikzpicture}[scale=0.7]
            \filldraw (-1,0) circle (3pt);
            \filldraw (1,0) circle (3pt) node [anchor=east] {$v_l$};
            \filldraw (0,1) circle (3pt);
            \filldraw (0,-1) circle (3pt) ;
            \filldraw (1.8,0.8) circle (3pt);
            \filldraw (1.8,-0.8) circle (3pt);
            \draw[thick] (-1,0)--(0,-1)--(1,0)--(0,1)--(-1,0);
            \draw[thick] (1,0)--(1.8,0.8);
            \draw[thick] (1,0)--(1.8,-0.8);
            \begin{scope}[xshift=6cm]
                \filldraw (-1,0) circle (3pt);
            \filldraw (1,0) circle (3pt) node [anchor=east] {$v_l$};
            \filldraw (0,1) circle (3pt);
            \filldraw (0,-1) circle (3pt) ;
            \filldraw (1.8,0.8) circle (3pt) node [anchor=south] {$u$};
            \filldraw (1.8,-0.8) circle (3pt);
             \filldraw (3,1.6) circle (3pt) node [anchor=south] {$w$};
            \filldraw (3,0.2) circle (3pt) node [anchor=south] {$v$};
            \draw[thick] (-1,0)--(0,-1)--(1,0)--(0,1)--(-1,0);
            \draw[thick] (1,0)--(1.8,0.8);
            \draw[thick] (1,0)--(1.8,-0.8);
            \draw[thick] (1.8,0.8)--(3,1.6);
            \draw[thick] (1.8,0.8)--(3,0.2);
            \end{scope}
        \end{tikzpicture}
        \caption{Example of $\widehat{G}$ for unicyclic graph $G$}
        \label{fig:G-hat}
    \end{figure}
    In the first case, $\widehat{G}$ is already an antenna graph. Consider the second case. Let $P$ be a longest path (of length at least two) in $T_l$ starting at vertex $v_l$. For example, in Figure~\ref{fig:G-hat}, the path $P: v_l-u-v$ is a longest path. Let $v$ be the pendant vertex of $T_l$ where path $P$ ends, and let $u$ be the vertex adjacent to $v$.
    It is clear that $u\neq v_l$, since length of $P$ is at least two. Since there are no even order pendant-paths in $\widehat{G}$, $u$ must have an adjacent vertex, say $w$, outside of $P$; otherwise $uv$ will be a pendant $P_2$ in $\widehat{G}$. If $w$ is not a pendant vertex, then the maximality of path $P$ is contradicted. Hence, $u$ has more than one pendant vertices adjacent to it, implying that $\widehat{G}$ is an antenna graph.
\end{proof}


In \cite{HOWLADER202574}, a full characterization of $C_k\odot_m P_1$ having property (P) was obtained. Later, the following alternative characterization of the same graph was obtained in \cite{SHARMA2025}. We also include a short proof.
\begin{proposition}\label{sharma-c_k.mP_1}
    For $k\in \N_{\geq 3}$ and $m\in \N_k$, $C_k\odot_m P_1$ has property (P) if and only if it admits a perfect matching.
\end{proposition}
\begin{proof}
    Let $J\subseteq V(C_k)$ is the collection of all vertices that are adjacent to a pendant vertex. By Proposition~\ref{prop:path-attachement}, we know that $C_k\odot_m P_1$ has property (P) if and only if $\mathcal{R}_{C_k\odot_m P_1}=C_k\setminus J$ has property (P). Notice that $C_k\setminus J$ is a collection of  paths. Thus, by Propositions~\ref{connected_comp_P} and \ref{prop:pv}\ref{pvpath}, it follows that all the paths in  $C_k\setminus J$ are even. Hence, $C_k\odot_m P_1$ has a (unique) perfect matching.
\end{proof}

\begin{proposition}\label{unicyclic-iff}
    A unicyclic graph $G$ has property (P) if and only if either $\widehat{G}$ is an odd cycle; or $G$ has a perfect matching. 
\end{proposition}
\begin{proof}
    Let $G$ be a unicyclic graph, and let the length of the unique cycle in $G$ be $k$. By Proposition~\ref{prop:T-iff-T-hat}, we know that $G$ has property (P) if and only if $\widehat{G}$ has property (P).

     \textbf{Necessity:} Suppose that $G$ has property (P). By Lemma~\ref{lem:Unicycic-hat} and Theorem~\ref{antenna-no}, there are following two possibilities: either $\widehat{G}=C_k$; or $\widehat{G}=C_k\odot_m P_1$ for some $m\in \N_k$. Since $\widehat{G}$ has property (P), by Proposition~\ref{sharma-c_k.mP_1}, we conclude that either $\widehat{G}$ is an odd cycle or it has a perfect matching.
     
    \textbf{Sufficiency:} By Proposition~\ref{prop:pv}\ref{pvcycle}, every cycle has property (P). If $G$ has a perfect matching, then so does $\widehat{G}$ (cf. Lemma~\ref{rem:matching}\ref{item-1}). Since an antenna graph does not have a perfect matching, by Lemma~\ref{lem:Unicycic-hat} and Proposition~\ref{sharma-c_k.mP_1}, we get the result. 

    This completes the proof.   
\end{proof}

\begin{theorem}\label{thm:tree}
    If a tree $T$ has property (P), then so does $T_+$.
\end{theorem}
\begin{proof}
    Let $T$ be a tree having property (P). By Proposition~\ref{prop:useful}, we know that $T$ admits a perfect matching. Hence $T_+$ also admits a perfect matching by Lemma~\ref{rem:matching}\ref{item-3}. Since $T_+$ is a unicyclic graph, it follows from Proposition~\ref{unicyclic-iff} that $T_+$ has property (P).
\end{proof}
\begin{remark}
    Note that the converse of the EP-conjecture is not true, even for trees. For example, consider $G:= P_3$. By Proposition~\ref{prop:pv}, $G$ does not have property (P) but $C_3=(P_3)_+:=P_3 + (v_1, v_3)$ has property (P).
\end{remark}

\subsection{The case of unicyclic graphs}

We know that an edge-one perturbation of a unicyclic graph is a bicyclic graph. Every bicyclic graph can be obtained by attaching successive pendant paths to either $\theta(p,q,r)$ or $\infty(p,q,r)$ or $\infty(p,q)$, and thus these are the only bicyclic graphs without a pendant vertex.

As a consequence of Theorems~\ref{thm:theta}, \ref{thm:infty(p,q)} and \ref{thm:infty(p,q,r)}, we first derive the following result.

\begin{theorem}\label{perf-mat-bicyc}
    If a bicyclic graph $G$ has perfect matching, then it has property (P).
\end{theorem}
\begin{proof}
    Let $G$ be a bicyclic graph with a perfect matching. By Theorem~\ref{prop:T-iff-T-hat}, it suffices to show that $\widehat{G}$ has property (P). We also make use of Lemma~\ref{rem:matching}\ref{item-1}, which states that $G$ has a perfect matching if and only if $\widehat{G}$ has a perfect matching. There are two cases to consider.
    \begin{enumerate}[label=\upshape(\roman*)]
        \item 
            Suppose that $\widehat{G}$ has a pendant vertex, say $v$, with the unique neighbour $u$. Notice that, either $\widehat{G}=\infty(p,q,r)\odot_m P_1$; or $\widehat{G}=\infty(p,q)\odot_m P_1$; or $\widehat{G}=\theta(p,q,r)\odot_m P_1$, for some $m\geq 1$. Hence, $u$ must either belong to one of the two cycles of $\widehat{G}$ or lie on the unique path joining two cycles. In the first case, $\widehat{G}\setminus \{u,v\}$ (deleting both $u$ and $v$) is either a unicyclic graph or a tree, and in the second case $\widehat{G}\setminus \{u,v\}$ is a union of two unicyclic graphs. 
            Since $\widehat{G}$ admits a perfect matching and $v$ is a pendant vertex, the graph $\widehat{G}\setminus \{u,v\}$ also admits a perfect matching. 
            Hence, by Propositions~\ref{unicyclic-iff}, \ref{connected_comp_P} and Theorem~\ref{prop:useful}\ref{tree-iff-sharma}, it follows that $\widehat{G}\setminus \{u,v\}$ has property (P). By Theorem~\ref{theorem:path-attachement}\ref{path-attachement:item(i)}, we conclude that $\widehat{G}$ has property~(P).
        \item 
            Suppose that $\widehat{G}$ does not have a pendant vertex. Then either $\widehat{G}$ is a theta graph; or $\widehat{G}=\infty(p,q,r)$ for some $p,r\in \N_{\geq 3}$ and $q\in \N\cup \{0\}$; or $\widehat{G}=\infty(p,q)$ for some $p,q\in \N_{\geq 3}$. The graph $\infty(p,q,r)$ does not have a perfect matching if all three parameters are odd. Similarly, $\infty(p,q,r)$ does not have a perfect matching if $q$ is odd and both $p,r$ are even, and $\infty(p,q)$ does not have a perfect matching if both $p$ and $q$ are even. Therefore we conclude from Theorems~\ref{thm:theta}, \ref{thm:infty(p,q)} and \ref{thm:infty(p,q,r)} that $\widehat{G}$ has property (P). \qedhere
    \end{enumerate}
\end{proof}

\begin{theorem}\label{thm:unicyclic_+}
    If a unicyclic graph $G$ possess property (P), then so does $G_+$.
\end{theorem}
\begin{proof}
     Let $\{v_1,\ldots, v_k\}$ denotes the vertices of $G$ corresponding to the unique cycle $C_k$. Let $T_1, \ldots, T_k$ be rooted trees with distinct roots $v_1, \ldots, v_k$, respectively, that share no vertices with each other and intersect $V(C_k)$ only at their respective roots. 
     Let $G$ has property (P) and $(u,v)$ be a perturbation edge in $G$ so that $G_+:=G+(u,v)$. 

    By Proposition~\ref{unicyclic-iff}, there are following two cases.
    \begin{enumerate}[label=\upshape(\roman*)]
        \item \textbf{(Case A:)} $G$ admits a perfect matching;
            
        \item \textbf{(Case B:)} $\widehat{G}=C_k$ for some odd $k\in \N_{\geq 3}$.
        
    \end{enumerate}

     If $G$ admits a perfect matching, then, by Lemma~\ref{rem:matching}\ref{item-3}, $G_+$ admits a perfect matching. Since $G_+$ is a bicyclic graph, we are done by Theorem~\ref{perf-mat-bicyc}. 
     
    Now consider Case B. By Proposition~\ref{prop:T-iff-T-hat}, it suffices to show that $\widehat{G_+}$ has property (P). There are further two cases to consider.
    \begin{enumerate}[label=\upshape(\roman*)]
        \item \textbf{(Sub-case BI:)} $\widehat{G_+}$ does not have any pendant vertex;
        \item \textbf{(Sub-case BII:)} $\widehat{G_+}$ has a pendant vertex.
    \end{enumerate}
    Suppose that $\widehat{G_+}$ does not have any pendant vertex. Since one of the two cycles in $\widehat{G_+}$ is $C_k$, it follows that either $\widehat{G_+}$ is a theta graph with at least one of the parameters even; or $\widehat{G_+}=\infty(p,q,r)$ with either $p$ or $r$ being odd; or $\widehat{G_+}=\infty(p,q)$ with either $p$ or $q$ being odd. 
    In any case, by Theorems~\ref{thm:theta}, \ref{thm:infty(p,q,r)} and \ref{thm:infty(p,q)}, it follows that $\widehat{G_+}$ has property (P). 
    
    We consider the Sub-case BII for the remainder of this proof. The idea behind the proof in this case is as follows. We first show that $\widehat{G_+}\setminus V(C_k)$ has perfect matching, then we calculate $\mathcal{R}_{\widehat{G_+}}$ and verify that each component of $\mathcal{R}_{\widehat{G_+}}$ has property (P). Then, by using Proposition~\ref{connected_comp_P}, we conclude that $\mathcal{R}_{\widehat{G_+}}$ has property (P). By Proposition~\ref{prop:path-attachement}, we get that $\widehat{G_+}$ has property (P), as required. 
    
    Since $\widehat{G}=C_k$, it follows that each tree $T_i\setminus\{v_i\}$ vanishes in the process $G\to \widehat{G}$. Hence, each $T_i\setminus\{v_i\}$ admit a perfect matching. Indeed, the collection of all pendant $P_2$ which are removed successively from $T_i\setminus \{v_i\}$, forms a perfect matching. For example, in Figure~\ref{fig:matching-edges} the blue colored edges represent perfect matchings. 
    \begin{figure}[H]
        \centering
        \begin{tikzpicture}[scale=0.7]
        \filldraw (0,0) circle (3pt);
        \filldraw (1,0) circle (3pt);
        \filldraw (1,1) circle (3pt);
        \filldraw (0,1) circle (3pt);
        \filldraw (-0.5,0.5) circle (3pt);
        
        \filldraw (2,0) circle (3pt);
        \filldraw (2,-1) circle (3pt);
        \filldraw (3,-1) circle (3pt);
        \filldraw (2,1) circle (3pt);
        \filldraw (2,2) circle (3pt);
        \filldraw (3,1) circle (3pt);
        \filldraw (3,2) circle (3pt);
        \filldraw (3,0) circle (3pt);
        \draw[thick] (0,0)--(1,0)--(1,1)--(0,1)--(-0.5,0.5)--(0,0);
        \draw[thick] (1,0)--(2,0);
        \draw[thick, blue] (2,0.2)--(3,0.2);
        \draw[thick, blue] (2,-1.2)--(3,-1.2);
        \draw[thick] (2,0)--(3,0);
        \draw[thick] (1,1)--(2,1)--(3,1)--(3,2);
        \draw[thick] (2,0)--(2,-1)--(3,-1);
        \draw[thick, blue] (1.8,1)--(1.8,2);
        \draw[thick, blue] (3.2,1)--(3.2,2);
        \draw[thick] (2,1)--(2,2);
        \draw[thick, ->] (4, 0.5)--(5.5, 0.5);
        \node at (1.3,-1.8) {$G$};
        \begin{scope}[xshift=7cm]
            \filldraw (0,0) circle (3pt);
        \filldraw (1,0) circle (3pt);
        \filldraw (1,1) circle (3pt);
        \filldraw (0,1) circle (3pt);
        \filldraw (-0.5,0.5) circle (3pt);
        \filldraw (2,1) circle (3pt);
        \filldraw (2,2) circle (3pt);
        \filldraw (2,0) circle (3pt);
        \filldraw (3,0) circle (3pt);
        \draw[thick] (1,0)--(2,0)--(3,0);
        \draw[thick] (0,0)--(1,0)--(1,1)--(0,1)--(-0.5,0.5)--(0,0);
        \draw[thick] (1,1)--(2,1);
        \draw[thick] (2,1)--(2,2);
        \draw[thick, ->] (3, 0.5)--(4.5, 0.5);
        \begin{scope}[xshift=6cm]
            \filldraw (0,0) circle (3pt);
        \filldraw (1,0) circle (3pt);
        \filldraw (1,1) circle (3pt);
        \filldraw (0,1) circle (3pt);
        \filldraw (-0.5,0.5) circle (3pt);
       \draw[thick] (0,0)--(1,0)--(1,1)--(0,1)--(-0.5,0.5)--(0,0);
        \node at (0.7,-1.3) {$\widehat{G}$};
        \end{scope}
        \end{scope}
    \end{tikzpicture}
        
        \caption{Example of unicyclic $G$ such that $\widehat{G}=C_k$}
        \label{fig:matching-edges}
    \end{figure}
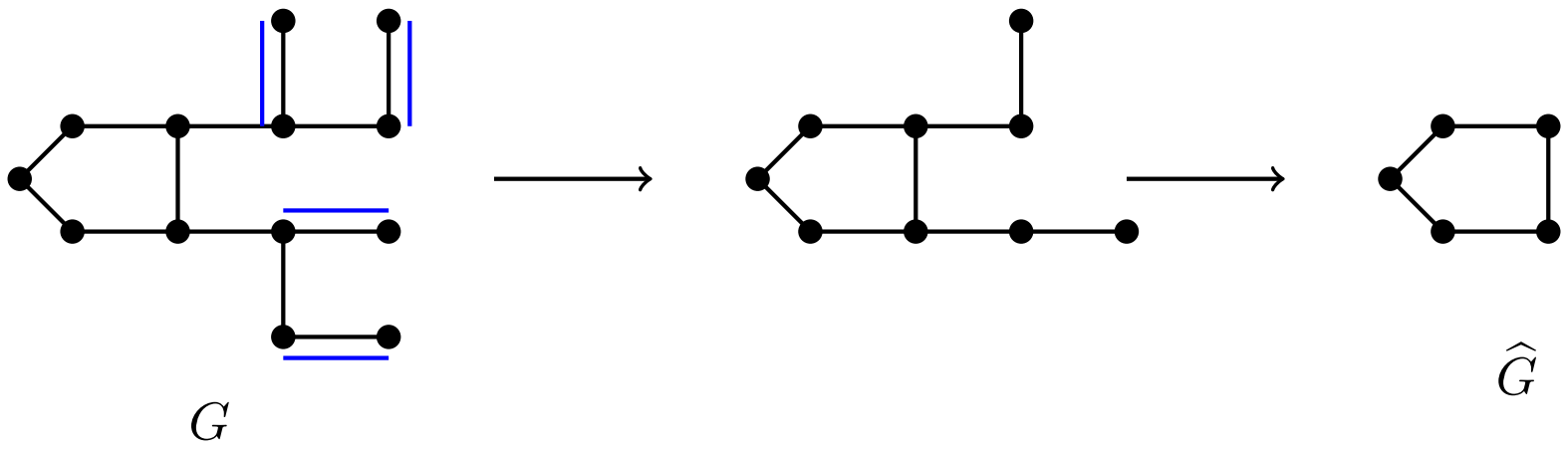
    Now, we show that the graph $\widehat{G_+}\setminus V(C_k)$ has a perfect matching. Notice that, if $u\in V(C_k)$ or $v\in V(C_k)$, then
    \[
        G_+\setminus V(C_k) = (T_1\setminus \{v_1\})\cup\cdots \cup (T_k\setminus \{v_k\});    
    \]
    or, else, if $u\in V(T_l\setminus \{v_l\})$  and $v\in V(T_m\setminus \{v_m\})$ for some $l\neq m\in \N_k$, then
    \[
        G_+\setminus V(C_k) =  \left(\bigcup_{\substack{i=1\\i\neq l, i\neq m}}^k T_i\setminus \{v_i\}\right) \cup T, \quad \text{where}~ T:=[(T_l\setminus \{v_l\})\cup (T_m\setminus\{v_m\})] + (u,v).
    \]
    Since each $T_i\setminus \{v_i\}$ admits a perfect matching, by Lemma~\ref{rem:matching}\ref{item-3}, it follows that $T$ admits a perfect matching. Since
    \[
        \widehat{G_+}\setminus V(C_k) = \widehat{(T_1\setminus \{v_1\})}\cup\cdots \cup \widehat{(T_k\setminus \{v_k\})}; 
    \]
    or
    \[
        \widehat{G_+}\setminus V(C_k) = \left(\bigcup_{\substack{i=1\\i\neq l, i\neq m}}^k \widehat{T_i\setminus \{v_i\}}\right) \cup \widehat{T},
    \]
    it follows that $\widehat{G_+}\setminus V(C_k)$ has a perfect matching. 
    
   Next, we show that $\mathcal{R}_{\widehat{G_+}}$ has property (P). Since $\widehat{G_+}$ has a pendant vertex, at least one of the endpoints of $(u,v)$ must lie on some tree $T_l\setminus \{v_l\}$; otherwise $\widehat{G_+}=\theta(p,2,k-p)$ does not have a pendant vertex. Now, depending on where the endpoints of the perturbation edge $(u,v)$ lies, there are three cases to consider: exactly one endpoint of $(u,v)$ lie on $T_l\setminus\{v_l\}$ for some $l\in \N_k$ and other endpoint lie on the cycle $C_k$; or both the endpoints of $(u,v)$ lie in $T_l\setminus \{v_l\}$ for some $1\leq l\leq k$; or $u\in V(T_l)\setminus \{v_l\}$ and $v\in V(T_m)\setminus \{v_m\}$ for some $1\leq l\neq m\leq k$.
    \begin{enumerate}[label=\upshape(\roman*)]
        \item \textbf{(Sub-sub-case BIIa):}
            Exactly one endpoint of $(u,v)$, say $v$, lie on $T_l\setminus\{v_l\}$ for some $l\in \N_k$ and other endpoint lie on the cycle $C_k$. Since every tree $T_m\setminus\{v_m\}$ , for $m\neq l$, remains invariant for the operation $G\to G_+$, they all vanish in the process $G_+\to \widehat{G_+}$. Hence, there are no pendant vertices attached to $V(C_k)$ in $\widehat{G_+}$. 
            \begin{itemize}
                \item 
                    If $u\neq v_l$, then $\widehat{G_+}=\theta(p,q,r)\odot_ m P_1$, where one of the two cycles is $C_k$, say the one formed by paths $P_p$ and $P_q$ (see, for e.g., Figures~\ref{fig:something}). \begin{figure}[H]
                \centering
                \begin{tikzpicture}[scale=0.6]
                    \filldraw (0,0) circle (3pt) node[anchor=north] {$v_l$};
                    \filldraw (0,2) circle (3pt)
                    node[anchor=south] {$u$};
                    \filldraw (-1,1) circle (3pt);
                    \draw[thick] (0,0)--(0,2)--(-1,1)--(0,0);
                    \filldraw (1,0) circle (3pt);
                    \filldraw (2,0) circle (3pt);
                    \filldraw (3,0) circle (3pt);
                    \filldraw (1,2) circle (3pt)
                    node[anchor=south] {$v$};
                    \filldraw (2,2) circle (3pt);
                    \filldraw (3,2) circle (3pt);
                     \filldraw (3,3) circle (3pt);
                    \filldraw (4,0.5) circle (3pt);
                     \filldraw (4,1.5) circle (3pt);
                    \filldraw (3,-1) circle (3pt);
                    \filldraw (1,0) circle (3pt);
                    \filldraw (1,0) circle (3pt);
                    \filldraw (1,0) circle (3pt);
                    \draw[thick] (1,2)--(2,2)--(3,2)--(3,3);
                    \draw[thick, red] (0,2)--(1,2);
                    \draw[thick] (3,2)--(4,1.5)--(4,0.5)--(3,0)--(2,0)--(1,0)--(0,0);
                    \draw[thick] (3,0)--(3,-1);
                    \draw[thick] (4,1.5)--(4,0.5);
                    \node[anchor=north] at (2, -1.1) {$\theta(3,2,12)\odot_2 P_1$};
                    \begin{scope}[xshift=7cm]
                    \filldraw (0,0) circle (3pt) node[anchor=north] {$v_l$};
                    \filldraw (0,2) circle (3pt)
                    node[anchor=south] {$u$};
                    \filldraw (-1,1) circle (3pt);
                    \draw[thick] (0,0)--(0,2)--(-1,1)--(0,0);
                    \draw[thick, red] (0,2)--(1,2);
                    \filldraw (1,0) circle (3pt);
                    \filldraw (2,0) circle (3pt);
                    \filldraw (1,2) circle (3pt)
                    node[anchor=south] {$v$};
                    \filldraw (2,2) circle (3pt);

                    \filldraw (4,0.5) circle (3pt);
                     \filldraw (4,1.5) circle (3pt);
                    \filldraw (1,0) circle (3pt);
                    \filldraw (1,0) circle (3pt);
                    \filldraw (1,0) circle (3pt);
                    \draw[thick] (1,2)--(2,2);
                    \draw[thick] (2,0)--(1,0)--(0,0);
                    \draw[thick] (4,1.5)--(4,0.5);
                    \node[anchor=north] at (2, -1.1) {$\mathcal{R}_{\theta(3,2,12)\odot_2 P_1}$};
                    \end{scope}
                \end{tikzpicture}
                \caption{Example for $\mathcal{R}_{\theta(p,q,r)\odot_m P_1}$}
                \label{fig:something}
            \end{figure}
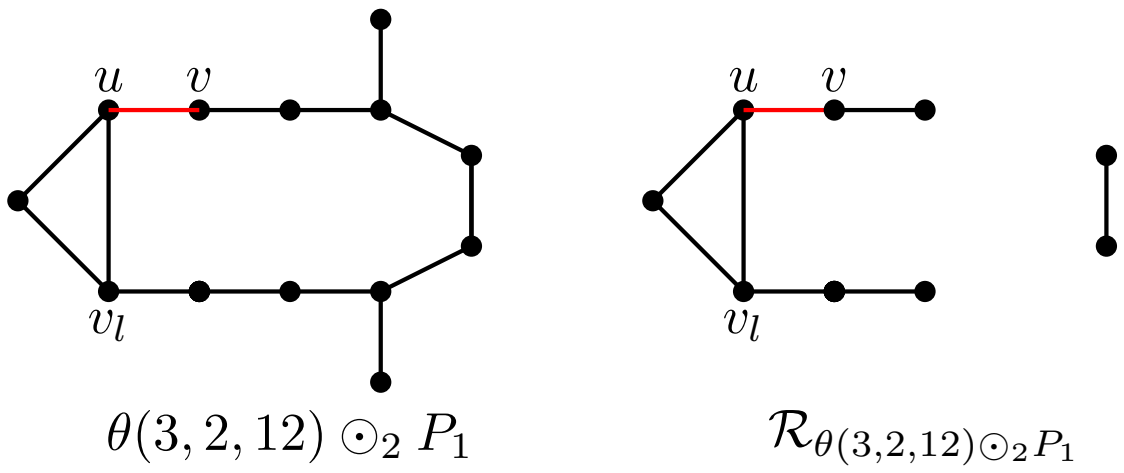
                Consider the graph $\mathcal{R}_{\widehat{G_+}}$ obtained by deleting all the $m$ pendant vertices along with their neighbours from $\widehat{G_+}$. Since vertices in $V(C_k)$ does not have any pendant neighbours, we get $\mathcal{R}_{\widehat{G_+}\setminus V(C_k)} = \mathcal{R}_{\widehat{G_+}}\setminus V(C_k)$, and so $\mathcal{R}_{\widehat{G_+}}\setminus V(C_k)$ admits a perfect matching by Lemma~\ref{rem:matching}\ref{item-2}.
                Hence, the possible components in $\mathcal{R}_{\widehat{G_+}}$ are:
                \begin{itemize}
                    \item 
                        $C_k$ with two even paths attached to two distinct vertices $u$ and $v_l$;
                    \item 
                        even order paths which are remnants of the path $P_r$ of $\theta(p,q,r)$.
                \end{itemize}
                Hence, by Theorem~\ref{theorem:path-attachement}\ref{path-attachement:item(ii)} and Proposition~\ref{prop:pv}, we get that each component of $\mathcal{R}_{\widehat{G_+}}$ has property (P). Thus, by  Proposition~\ref{connected_comp_P}, it follows that $\mathcal{R}_{\widehat{G_+}}$ has property (P).
                     
                \item 
                    If $v_l=u$, then $\widehat{G_+}=\infty(k, r)\odot_m P_1,$ (see, for e.g., Figure~\ref{fig:something-2}).  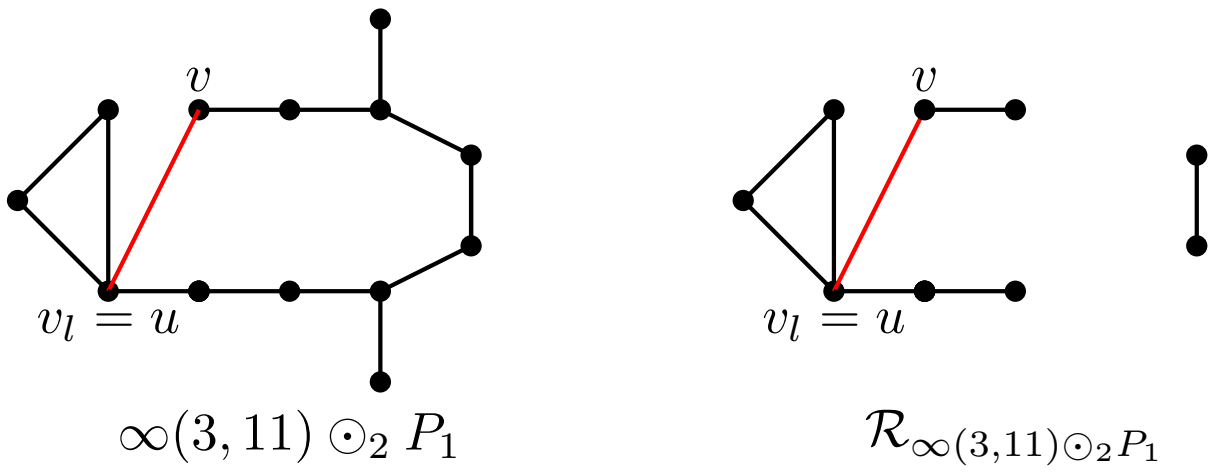
\begin{figure}[H]
                \centering
                \begin{tikzpicture}[scale=0.6]
                     \filldraw (0,0) circle (3pt) node[anchor=north] {$v_l=u$};
                    \filldraw (0,2) circle (3pt);
                    \filldraw (-1,1) circle (3pt);
                    \draw[thick] (0,0)--(0,2)--(-1,1)--(0,0);
                    \filldraw (1,0) circle (3pt);
                    \filldraw (2,0) circle (3pt);
                    \filldraw (3,0) circle (3pt);
                    \filldraw (1,2) circle (3pt) node[anchor=south] {$v$};
                    \filldraw (2,2) circle (3pt);
                    \filldraw (3,2) circle (3pt);
                     \filldraw (3,3) circle (3pt);
                    \filldraw (4,0.5) circle (3pt);
                     \filldraw (4,1.5) circle (3pt);
                    \filldraw (3,-1) circle (3pt);
                    \filldraw (1,0) circle (3pt);
                    \filldraw (1,0) circle (3pt);
                    \filldraw (1,0) circle (3pt);
                    \draw[thick] (1,2)--(2,2)--(3,2)--(3,3);
                    \draw[thick, red] (0,0)--(1,2);
                    \draw[thick] (3,2)--(4,1.5)--(4,0.5)--(3,0)--(2,0)--(1,0)--(0,0);
                    \draw[thick] (3,0)--(3,-1);
                    \draw[thick] (4,1.5)--(4,0.5);
                    \node[anchor=north] at (2, -1.1) {$\infty(3,11)\odot_2 P_1$};
                    \begin{scope}[xshift=8cm]
                    \filldraw (0,0) circle (3pt) node[anchor=north] {$v_l=u$};
                    \filldraw (0,2) circle (3pt);
                    \filldraw (-1,1) circle (3pt);
                    \draw[thick] (0,0)--(0,2)--(-1,1)--(0,0);
                    \draw[thick, red] (0,0)--(1,2);
                    \filldraw (1,0) circle (3pt);
                    \filldraw (2,0) circle (3pt);
                    \filldraw (1,2) circle (3pt) node[anchor=south] {$v$};
                    \filldraw (2,2) circle (3pt);

                    \filldraw (4,0.5) circle (3pt);
                     \filldraw (4,1.5) circle (3pt);
                    \filldraw (1,0) circle (3pt);
                    \filldraw (1,0) circle (3pt);
                    \filldraw (1,0) circle (3pt);
                    \draw[thick] (1,2)--(2,2);
                    \draw[thick] (2,0)--(1,0)--(0,0);
                    \draw[thick] (4,1.5)--(4,0.5);
                    \node[anchor=north] at (2, -1.1) {$\mathcal{R}_{\infty(3,11)\odot_2 P_1}$};
                    \end{scope}
                \end{tikzpicture}
                \caption{Example for $\mathcal{R}_{\infty(p,q)\odot_m P_1}$}
                \label{fig:something-2}
            \end{figure}
            Similar to the first case, here $\mathcal{R}_{\widehat{G_+}}$ is the union of graphs whose possible components are
            \begin{itemize}
                \item 
                    $C_k$ with two even paths attached to a single vertex;
                \item 
                    even order paths.
            \end{itemize}
            Since each component has property (P), it follows that $\mathcal{R}_{\widehat{G_+}}$ has property (P). 
            \end{itemize}
        \item \textbf{(Sub-sub-case BIIb):}
            Suppose that both the endpoints of $(u,v)$ lie in $T_l\setminus \{v_l\}$ for some $1\leq l\leq k$ (see, for e.g., Figure~\ref{fig:something-3}). Hence, in this case $\widehat{G_+}=\infty(k,q,r)\odot_m P_1$. Since $\mathcal{R}_{\widehat{G_+}}\setminus V(C_k)$ has a perfect matching, possible components of $\mathcal{R}_{\widehat{G_+}}$ are:
            \begin{itemize}
                \item [--]
                    $C_k\centerdot P_{m}$ for some even $m\in \N$, where $P_m$ is attached at vertex $v_l$;
                \item [--]
                    a unicyclic graph with a perfect matching;
                \item [--]
                    even order paths.
            \end{itemize}
              Since each component has property (P), it follows that $\mathcal{R}_{\widehat{G_+}}$ has property (P).
            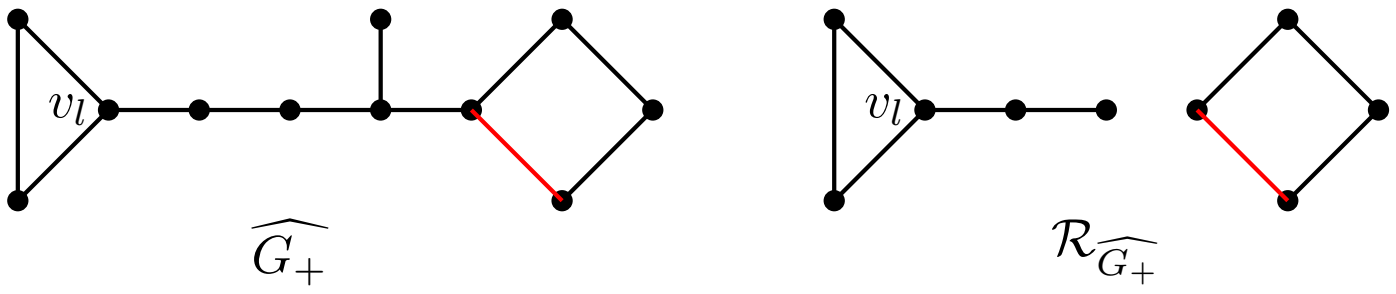
\begin{figure}[H]
                \centering   
                \begin{tikzpicture}[scale=0.6]
                    \filldraw (0,0) circle (3pt);
                    \filldraw (0,2) circle (3pt);
                    \filldraw (1,1) circle (3pt) node[anchor=east] {$v_l$};

                    \draw[thick] (0,0)--(0,2)--(1,1)--(0,0);

                    \filldraw (2,1) circle (3pt);
                    \filldraw (3,1) circle (3pt);
                    \filldraw (4,1) circle (3pt);
                    \filldraw (4,2) circle (3pt);
                    \filldraw (5,1) circle (3pt);
                    \filldraw (6,2) circle (3pt);
                    \filldraw (7,1) circle (3pt);
                    \filldraw (6,0) circle (3pt);
                    \draw[thick] (1,1)--(2,1)--(3,1)--(4,1)--(4,2);
                    \draw[thick] (4,1)--(5,1)--(6,2)--(7,1)--(6,0);
                    \draw[thick, red] (6,0)--(5,1);
                    \node[anchor=north] at (3,0) {${\widehat{G_+}}$};
                    \begin{scope}[xshift=9cm]
                    \filldraw (0,0) circle (3pt);
                    \filldraw (0,2) circle (3pt);
                    \filldraw (1,1) circle (3pt) node[anchor=east] {$v_l$};

                    \draw[thick] (0,0)--(0,2)--(1,1)--(0,0);

                    \filldraw (2,1) circle (3pt);
                    \filldraw (3,1) circle (3pt);
                    \filldraw (4,1) circle (3pt);
                    \filldraw (5,2) circle (3pt);
                    \filldraw (6,1) circle (3pt);
                    \filldraw (5,0) circle (3pt);
                    \draw[thick] (1,1)--(2,1)--(3,1);
                    \draw[thick] (4,1)--(5,2)--(6,1)--(5,0);
                    \draw[thick, red] (5,0)--(4,1);
                    \node[anchor=north] at (3,0) {$\mathcal{R}_{\widehat{G_+}}$};
                    \end{scope}
                \end{tikzpicture}
                \caption{Example of $\mathcal{R}_{\widehat{G_+}}$ when both endpoints lie in same tree}
                \label{fig:something-3}
            \end{figure}
        \item \textbf{(Sub-sub-case BIIc):}
            Let $u\in V(T_l)\setminus \{v_l\}$ and $v\in V(T_m)\setminus \{v_m\}$ for some $1\leq l\neq m\leq k$. In this case $\widehat{G_+}=\theta(p,q,r)\odot_m P_1$ where one $p+q-2=k$ and all the pendants are attached to the remaining path i.e., to the vertices in $V(\widehat{G_+})\setminus V(C_k)$. The graph in this case is similar to that of in Figure~\ref{fig:something}, except for the location of perturbation edge. 
            Since both $T_l\setminus \{v_l\}$ and $T_m\setminus\{v_m\}$ have perfect matching, the graph $T:=(T_l\setminus \{v_l\} \cup T_m\setminus\{v_m\}) + (u,v)$ has a perfect matching. Notice that $\widehat{G_+}\setminus V(C_k) = \widehat{T}$. In this case, the possible components in $\mathcal{R}_{\widehat{G_+}}$ are:
            \begin{itemize}
                \item [--]
                    $C_k$ with two even paths attached to two distinct vertices;
                \item [--]
                    even order paths.
            \end{itemize}
            Hence, $\mathcal{R}_{\widehat{G_+}}$ has property (P). 
    \end{enumerate}
    All the cases are covered, hence the proof is completed.
\end{proof}

\begin{remark}
   By Theorem~\ref{thm:unicyclic_+}, we conclude that EP-conjecture is valid for every unicyclic graph. 

\end{remark}


\section{Discussion on Claim~\ref{conj-2} and Conjecture~\ref{conj-3}} \label{sec:discussion}

Claim~\ref{conj-2} seems promising due to Theorem~\ref{prop:useful}\ref{tree-iff-sharma} and Proposition~\ref{unicyclic-iff}. However, we give a counter-example for the `only if' part of Claim~\ref{conj-2}, and then we show that the validity of EP-conjecture implies that of Conjecture~\ref{conj-3}.
\begin{example}\label{ex:conj-2}
    Consider the following graph $G$. 
    \begin{figure}[H]
    \centering
    \begin{tikzpicture}[scale=0.7]
        \filldraw (0,0) circle (3pt) node [anchor=south] {$v_3$};
        \filldraw (1,0) circle (3pt) node [anchor=north] {$v_4$};
        \filldraw (-2,1) circle (3pt) node  [anchor=south] {$v_1$};
        \filldraw (-2,-1) circle (3pt) node [anchor=north] {$v_2$};
        \filldraw (4,1) circle (3pt) node [anchor=south] {$v_7$};
        \filldraw (4,-1) circle (3pt) node [anchor=north] {$v_8$};
        \filldraw (1,1.5) circle (3pt) node [anchor=south] {$v_5$};
        \filldraw (2,0) circle (3pt) node [anchor=south] {$v_6$};
        \draw[thick] (0,0)--(-2,1)--(-2,-1)--(0,0)--(1,0);
        \draw[thick] (1,0)--(2,0)--(4,1)--(4,-1)--(2,0);
        \draw[thick] (1,0)--(1,1.5);
    \end{tikzpicture}
    \caption{Example of a graph having property (P) but not a perfect matching}
\end{figure}
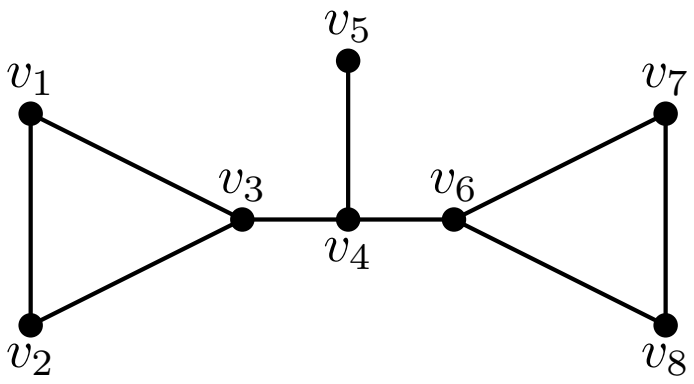

Let $S\subseteq E(G)$ be a matching. If $S$ covers vertex $v_5$, then $(v_4, v_5)\in S$. If $S$ covers vertex $v_3$, then either $(v_1, v_3)\in S$; or $(v_2, v_3)\in S$.
In any case, either $v_1$ or $v_2$ cannot be covered by $S$. 
Hence, there does not exist a matching in $G$ that covers all vertices. 
Next, we prove that $G$ has property (P).
Notice that $\mathcal{R}_G$ is a union of two cycles. Since every cycle has property (P), by Proposition~\ref{connected_comp_P}, we conclude that $\mathcal{R}_G$ has property (P). Hence, $G$ has property (P) by Proposition~\ref{prop:path-attachement}.
\end{example}
\begin{theorem}
    EP-conjecture $\implies$ Conjecture~\ref{conj-3}.
\end{theorem}
\begin{proof}
    Suppose that EP-conjecture is true. Let $S\subseteq E(G)$ be a perfect matching. If $E(G)=S$, then we are already done by Propositions~\ref{connected_comp_P} and \ref{prop:pv}\ref{pvpath}. Let $S\subsetneq E(G)$ and $e\in E(G)\setminus S$. Consider the graph $H:=(V(G), S)$. We know that $H$ has property (P). Then, by EP-conjecture, it follows that $H_+:=H + e$ has property (P). If $H_+=G$, then we are done, else we perform the same procedure inductively to cover all the edges of $G$ while preserving property (P). This completes the proof. 
\end{proof}

\section{Concluding remarks}

We have considered two new graph operations, namely edge-expansion and edge-one perturbation of a graph. We showed that edge-expansion preserves property (P). We make the following two conjectures regarding edge-one perturbation.
\begin{enumerate}
    \item (EP-conjecture)
        If a non-complete graph $G$ has property (P), then so does $G_+$.
    \item (Weak EP-conjecture)
        Let $G$ be a non-complete graph having property (P). Then there exists a perturbation edge $(v_i,v_j)$ such that $G_+:=G + (v_i,v_j)$ has property (P).
\end{enumerate}

We have showed that EP-conjecture is valid for trees and unicyclic graphs. We established the validity of weak EP-conjecture for all the path graphs, unicyclic graphs and bipartite graphs with perfect matching. 
However, both conjectures remain open for an arbitrary graph. We have also formulated an open problem (Problem~\ref{prob}).
\vspace{0.5cm}

\textbf{Acknowledgments:}
I thank Mr. Florian Boisen for his suggestions on the structure of the manuscript. I also thank Dr. Balaji Kadam and Ms. Nikita Saharan for their comments and suggestions. I thank Indian Institute of Technology Bombay, India for offering me a postdoctoral research position.


\begin{thebibliography}{10}
    \bibitem{And}{M. Andelić, C. M. Da Fonseca, and R. Mamede. On the number of P-vertices of some graphs. {\it Linear algebra and its applications}, 434(2):514–525, 2011.}
    
    \bibitem{And1}{M. Anđelić, A. Erić, and C. da Fonseca. Nonsingular acyclic matrices with full number of P-vertices. {\it Linear and Multilinear Algebra}, 61(1):49–57, 2013.}
    
    \bibitem{HOWLADER202574}{A. Howlader, P. R. Raickwade, and K. C. Sivakumar. The full p-vertex problem for unicyclic graphs. {\it Linear Algebra and its Applications}, 713:74–89, 2025}
    
    \bibitem{SHARMA2025}{K. Sharma and S. K. Panda. The p-vertex problem for symmetric matrices whose associated graphs admit perfect matchings. {\it Linear Algebra and its Applications}, 2025}
    
    \bibitem{Kim}{I.-J. Kim and B. L. Shader. Non-singular acyclic matrices. {\it Linear and Multilinear Algebra}, 57(4):399–407, 2009.}
    
    \bibitem{Du1}{Z. Du and C. M. Da Fonseca. The singular acyclic matrices with maximal number of 
    P-vertices. {\it Linear Algebra and its Applications}, 438(5):2274–2279, 2013}
    
    \bibitem{Eri}{A. Erić and C. M. da Fonseca. The maximum number of p-vertices of some nonsingular double star matrices. {\it Discrete Mathematics}, 313(20):2192–2194, 2013.}
    
    \bibitem{Kim0}{I.-J. Kim and B. L. Shader. On Fiedler and Parter vertices of acyclic matrices. {\it Linear algebra and its applications}, 428(11-12):2601–2613, 2008.}
    \bibitem{arunkumar2026zerosuminverserealizationpropertyp}{G. Arunkumar, A. Pahari, and P. Samanta. Zero-sum inverse realization and property (P) under join operations, preprint, 2026}
    
    \bibitem{KLEIN1982109}{D. Klein. Treediagonal matrices and their inverses. {\it Linear Algebra and its Applications}, 42:109–117, 1982.}
    \bibitem{arunkumar2026pvertexproblemgraphsperfect}{G. Arunkumar and U. S. Jerisha. The P-vertex problem for graphs with perfect matchings, 2026. Preprint.}

    \bibitem{Jhon} C. R. Johnson and B. D. Sutton. Hermitian matrices, eigenvalue multiplicities, and eigen vector components. {\it SIAM journal on matrix analysis and applications}, 26(2):390–399, 2004.

    \bibitem{PRATIHAR2026} S. Pratihar and K. C. Sivakumar. Inverse treediagonal z-matrices. Linear Algebra and its Applications, 2026.

    \bibitem{howlader2026pvertexproblembasebicyclic} A. Howlader, I. Mahato, P. Raickwade, and K. C. Sivakumar. The full P-vertex problem for base bicyclic graphs, 2026.

    \bibitem{GOUVEIA2022106820} J. Gouveia, A. Kovačec, and M. Saee. On sums of squares of k-nomials. Journal of Pure and Applied Algebra, 226(1):106820, 2022.

    \bibitem{Encinas22112026} A. M. Encinas, K. Kranthi Priya, and K. C. Sivakumar. Graphs of moore–penrose inverse of matrices possessing the treeangle property. Linear and Multilinear Algebra, 74(17):2274–2290, 2026.
\end{thebibliography}
\end{document}